\documentclass[11pt,a4paper]{amsart}
\usepackage{amsmath,amsfonts,lmodern}
\usepackage{amsthm,amssymb,latexsym}
\usepackage[active]{srcltx}
\usepackage{verbatim,enumerate,multicol,mathtools,tikz,xspace} 
\usepackage[colorlinks]{hyperref}
\usepackage[english]{babel}
\usepackage[utf8]{inputenc}
\newtheorem{theorem}{Theorem}[section]

\newtheorem{proposition}[theorem]{Proposition}

\newtheorem{corollary}[theorem]{Corollary}
\newtheorem{example}[theorem]{Example}
\newtheorem{remark}[theorem]{Remark}

\newcommand{\A}{\mathbb A}
\newcommand{\F}{\mathbb F}
\newcommand{\K}{\mathbb K}

\newcommand{\Pp}{\mathbb P}

\newcommand{\fq}{\F_{\hskip-0.7mm q}}

\newcommand{\cfq}{\overline{\F}_{\hskip-0.7mm q}}
\newcommand{\bfs}{\boldsymbol}

\begin{document}
\title[Generalized fully triangular and Markoff-Hurwitz equations]{Point estimates for generalized fully triangular and Markoff-Hurwitz equations over finite fields}
\author[M. Abdon]{
Miriam Abd\'on${}^{1}$}
\author[D. Oliveira]{
Daniela Oliveira${}^{2}$}
\author[J. Capaverde]{
Juliane Capaverde${}^{3}$}
\author[M. P\'erez]{
Mariana P\'erez${}^{4,5}$}
\author[M. Privitelli]{
Melina Privitelli${}^{4,5}$}

\address{${}^{1}$ Instituto de Matemática e Estatística, Universidade Federal Fluminense, Niterói, RJ 24210-201, Brazil}
\email{miriam\_abdon@id.uff.br}

\address{${}^{2}$ Universidade Federal de Minas Gerais, Belo Horizonte MG, Brazil.}
\email{danielaalvesoliveira@ufmg.br}

\address{${}^{3}$ Departamento de Matemática Pura e Aplicada, Universidade Federal do Rio Grande do Sul, Avenida Bento Gonçalves, 9500, Porto Alegre, RS 91509-900, Brazil.}
\email{juliane.capaverde@ufrgs.br}

\address{${}^{4}$ Consejo Nacional de Investigaciones Científicas y Técnicas (CONICET),
Ar\-gentina}

\address{${}^{5}$Universidad Nacional de Hurlingham (UNAHUR), CONICET, Laboratorio de Investigación en Geometría y Álgebra (LIGA)\\ Hurlingham, Argentina}
\email{\{mariana.perez,melina.privitelli\}@unahur.edu.ar}

\thanks{The authors were partially supported by the grants
%Juliane
FAPERGS 25/2551-0002911-2, PIUNAHUR$2025$ and $PIU2025TG_{}{20}$}


\begin{abstract}
Let $\mathbb F_q$ be the finite field with $q$ elements. We study the number of rational zeros of generalized fully triangular polynomials of the form
\[F=a_1T_1+\cdots+a_nT_n+a-bX_1\cdots X_n,\qquad T_i=X_1^{d_{1i}}\cdots  X_i^{d_{ii}},\]
where $a,a_1,\ldots,a_n\in\mathbb F_q^*$, $b\in\mathbb F_q$, and $d_{ji}\geq 1$. We establish sufficient conditions for the absolute irreducibility of these polynomials using two approaches: an analysis of the singular locus of the associated hypersurfaces and a criterion based on Newton polytopes. As a consequence, we derive explicit estimates for the number of rational zeros, with error term of order $q^{n-3/2}$, and obtain sufficient conditions for the existence of rational solutions.

We also establish sufficient arithmetic conditions for a generalized fully triangular polynomial to be totally $*$--equivalent to a generalized Markoff--Hurwitz polynomial. This equivalence allows us to transfer point-counting estimates between the two families. In particular, we obtain improved estimates for fully triangular polynomials that are totally $*$--equivalent to diagonal polynomials of arbitrary degree, extending previous results restricted to the linear and quadratic
cases. Moreover, we derive estimates for generalized Markoff--Hurwitz equations with distinct diagonal exponents, including cases not covered by the available estimates for this family.
\end{abstract}

\maketitle

\section{Introduction}

Let $\mathbb F_q$ be the finite field with $q=p^r$ elements. Polynomial equations over finite fields arise in several areas of mathematics and its applications, including number theory, algebraic geometry, coding theory, and cryptography. Determining the existence and the number of their rational solutions (that is, solutions with coordinates in $\mathbb F_q$) is a fundamental problem. Despite the availability of general algorithms, solving polynomial systems over finite fields remains computationally difficult: deciding whether such a system has a solution is NP-complete, even when all its equations are quadratic (see, e.g., \cite{MR1772028}). This computational difficulty motivates the study of structured families of equations for which explicit counting formulas or effective estimates can be obtained. In particular, lower bounds for the number of rational solutions may provide explicit sufficient conditions for their existence, even when an exact count is unavailable.

In this paper, we study a family of polynomial equations defined by
\begin{equation}\label{def: polinomio}
F=a_1T_1+\cdots+a_nT_n+a-bX_1\cdots X_n,
\end{equation}
where $a_1,\ldots,a_n,a\in\mathbb F_q^*$, $b\in\mathbb F_q$,
\[ T_i=X_1^{d_{1i}}\cdots X_i^{d_{ii}}, \qquad d_{ji}\geq 1 \quad (1\leq j\leq i\leq n). \]
We call such polynomials \emph{generalized fully triangular polynomials}. When $b=0$, we simply call them \emph{fully triangular polynomials}. The triangular structure of the monomials makes this family amenable to algebraic and arithmetic methods, while the additional product term allows us to consider equations that are closely related to generalized Markoff--Hurwitz equations.

The number of rational solutions of triangular equations over finite fields has been studied under various arithmetic assumptions on the exponents. W. Wang and Q. Sun \cite{MR2129676} obtained explicit counting formulas for equations of the form
\[ a_1T_1+\cdots+a_nT_n+a=0, \]
allowing nonnegative exponents in the monomials, when the product of the diagonal exponents is relatively prime to $q-1$. They also considered the case in which this condition does not hold, using character sums to express the number of solutions with nonzero coordinates in terms of Gauss sums, and deriving estimates from these expressions. W. Cao and Q. Sun \cite{MR2357656} extended this approach by imposing conditions on exponent matrices, considering equations of the form
\[ \sum_{j=1}^{m}a_jX_1^{d_{1j}}\cdots X_n^{d_{nj}}=0, \qquad a_j\in\mathbb F_q^*,\quad d_{ij}>0. \]
Subsequently, S. Hu, Hong, and Zhao \cite{MR3360333} used Smith normal forms of exponent matrices to derive counting formulas for a broader family of hypersurfaces with nested monomial supports. Their results include the equations considered here over fields of odd characteristic. Although their general formulas involve auxiliary counts subject to congruence conditions, they yield fully evaluated expressions under additional arithmetic hypotheses.

Another approach to counting solutions of triangular equations is based on $*$--equivalence with diagonal polynomials. More recently, J. Coelho and F. Brochero Martínez \cite{MR4673988} established sufficient arithmetic conditions for fully triangular polynomials to be totally $*$--equivalent to diagonal polynomials, obtaining explicit counting formulas in the linear and diagonal quadratic cases. In a related direction, Coelho \cite{Coelho2024} studied equations in which every monomial involves all the variables. Using $*$--equivalence with diagonal equations and evaluations of pure Gauss sums, he obtained explicit counting formulas under suitable arithmetic hypotheses. Although these equations form a different family from the triangular ones considered here, this work illustrates the usefulness of reductions to diagonal polynomials in the study of rational points over finite fields.

The results mentioned above provide exact counts in several important cases. However, evaluating the auxiliary quantities appearing in general counting formulas may require additional
arithmetic work. This motivates the search for explicit estimates under alternative hypotheses. Our first goal is to establish sufficient conditions for the absolute irreducibility of generalized fully triangular polynomials and to use these conditions to estimate the number of their rational zeros.

More precisely, under suitable conditions on the coefficients and exponents, stated in Theorem~\ref{prop:bound-H}, we prove that the hypersurface defined by $F$ is absolutely irreducible. Applying the estimate of A. Cafure and G. Matera \cite{MR2206396}, we obtain
\[ \big|N(F)-q^{n-1}\big| \leq (D-1)(D-2)q^{n-3/2} +5D^{13/3}q^{n-2}, \]
where $N(F)$ denotes the number of rational zeros of $F$ and
\[ D=\max_{1\leq i\leq n}\deg T_i. \]
We obtain absolute irreducibility criteria through two different methods: an analysis of the singular locus of the hypersurface and a criterion based on Newton polytopes. These approaches apply under different assumptions on the coefficients and exponents, and therefore complement each other.

A second goal of this paper is to exploit the connection between generalized fully triangular polynomials and generalized Markoff--Hurwitz equations. The latter are equations of the form
\[ a_1X_1^{e_1}+\cdots+a_nX_n^{e_n}+a =bX_1^{w_1}\cdots X_n^{w_n}, \]
where $a,a_1,\ldots,a_n,b\in\mathbb F_q^*$ and the exponents are positive integers. These equations belong to the broader family of Markoff--Hurwitz-type equations
\[ (a_1X_1^{e_1}+\cdots+a_nX_n^{e_n}+a)^k = bX_1^{w_1}\cdots X_n^{w_n}. \]
The classical Markoff--Hurwitz equation corresponds to $e_i=2$, $w_i=1$, $k=1$, and $a=0$, with $n\geq 3$. It was initially studied by A. Markoff \cite{Markoff} in connection with Diophantine approximation and later extended by A. Hurwitz \cite{Hurwitz}.

The study of Markoff--Hurwitz-type equations over finite fields was initiated by L. Carlitz \cite{Carlitz}, who expressed the number of solutions in terms of Jacobsthal sums in certain cases. Subsequently, I. Baoulina \cite{Baoulina1,Baoulina2,Baoulina3} studied several generalizations using character sums and combinatorial methods. More recently, in \cite{ABDON2026102733}, we obtained estimates for the number of rational solutions of equations of the form
\[ \left(a_1X_1^m+\cdots+a_nX_n^m+a\right)^k = bX_1\cdots X_n,\]
and established sufficient conditions for the existence of solutions with all coordinates nonzero.

In the present paper, the connection between the two families is made precise through $*$--equivalence. We establish sufficient arithmetic conditions under which a generalized fully triangular polynomial is totally $*$--equivalent to a generalized Markoff--Hurwitz polynomial. This allows us to transfer estimates for diagonal equations to the triangular setting and, conversely, to obtain estimates for generalized Markoff--Hurwitz equations under suitable hypotheses. In particular, for certain families, the resulting bounds improve upon those obtained directly from absolute irreducibility.

The paper is organized as follows. In Section~\ref{preliminares}, we recall the algebraic geometry notions and basic results used throughout the paper. In Section~\ref{sec:singular}, we establish absolute irreducibility criteria for generalized fully triangular polynomials, using both the singular locus and Newton polytopes, and derive the corresponding point-counting estimates. In
Section~\ref{Hurwitz}, we obtain an estimate for the number of rational solutions of generalized Markoff--Hurwitz equations under an absolute irreducibility hypothesis. In Section~\ref{sect:starequiv}, we study $*$--equivalence between generalized fully triangular and generalized Markoff--Hurwitz polynomials. We use this equivalence to transfer point-counting
estimates and, in particular, obtain bounds that improve upon those of the earlier sections for certain families. Finally, in Section~\ref{ejemplos}, we present examples illustrating the
irreducibility criteria, the point-counting estimates, and the situations in which $*$--equivalence yields sharper bounds.

\section{Preliminaries} \label{preliminares}

In this section we recall the notation and basic facts used throughout the paper. For general background on algebraic geometry, we refer to \cite{Kunz85,Shafarevich94}.

Let $q=p^r$, where $p$ is a prime and $r\geq 1$, so that $p=\operatorname{char}(\mathbb{F}_q)$. Let $\cfq$ denote an algebraic closure of $\fq$. Let $\K$ be any of the fields $\fq$ or $\cfq$. We denote by $\A^n$ the affine $n$--dimensional space $\cfq{\!}^{n}$ and by $\Pp^n$ the projective $n$--dimensional space over $\cfq$. Both spaces are endowed with their respective Zariski topologies over $\K$, for which a closed set is the zero locus of a set of polynomials of
$\K[X_1,\ldots, X_n]$, or of a set of homogeneous polynomials of $\K[X_0,\ldots, X_n]$.

A subset $V\subset \Pp^n$ is a {\em projective variety defined over} $\K$ (or a projective $\K$--variety for short) if it is the set of common zeros in $\Pp^n$ of homogeneous polynomials $F_1,\ldots, F_m$ in $\K[X_0 ,\ldots, X_n]$. Correspondingly, an {\em affine variety of $\A^n$ defined over} $\K$ (or an affine $\K$--variety) is the set of common zeros in $\A^n$ of polynomials $F_1,\ldots, F_{m}$ in $\K[X_1,\ldots, X_n]$. In both cases we say that $V$ is \emph{defined} by the polynomials $F_1,\ldots, F_m$. An affine $\mathbb{K}$-variety $H\subset\mathbb{A}^n$ is called a {\em hypersurface} if $H=V(F)$ for some nonconstant polynomial
$F\in\mathbb{K}[X_1,\ldots,X_n]$. Similarly, a projective $\mathbb{K}$-variety $H \subset \mathbb{P}^n$ is called a hypersurface if $H=V(F)$ for some nonzero homogeneous polynomial
$F\in\mathbb{K}[X_0,\ldots,X_n]$ of positive degree. We think a projective or affine $\K$--variety
to be endowed with the induced Zariski topology. We shall denote by $\{F_1=0,\ldots, F_m=0\}$ or $V(F_1,\ldots,F_m)$ the affine or projective $\K$--variety consisting of the common zeros of
$F_1,\ldots, F_m$.

A $\K$--variety $V$ is {\em irreducible} if it cannot be expressed as a finite union of proper $\K$--subvarieties of $V$. Further, $V$ is {\em absolutely irreducible} if it is $\cfq$--irreducible as an $\cfq$--variety. Any $\mathbb{K}$--variety $V$ can be expressed as an irredundant
union $V=C_1\cup\cdots\cup C_s$ of irreducible $\mathbb{K}$-varieties (respectively, absolutely irreducible $\overline{\mathbb{F}}_q$--varieties), unique up to reordering, called the irreducible $\mathbb{K}$--components (respectively, absolutely irreducible components) of $V$.

The {\em dimension} $\dim V$ of $V$ is the length $r$ of a longest chain $V_0\varsubsetneq V_1 \varsubsetneq \cdots \varsubsetneq V_r$ of nonempty irreducible $\K$--varieties contained in $V$.

For an affine $\mathbb{K}$-variety $V\subset\mathbb{A}^n$, its defining ideal $I(V)$ consists of all polynomials in $\mathbb{K}[X_1,\ldots,X_n]$ vanishing on $V$. For a projective $\mathbb{K}$-variety $V\subset\mathbb{P}^n$, $I(V)$ is the homogeneous ideal generated by all homogeneous
polynomials in $\mathbb{K}[X_0,\ldots,X_n]$ vanishing on $V$. 

Let $V\subset\mathbb{A}^n$ be a $\mathbb{K}$-variety and $\bfs{x}$ a point of $V$. The {\em dimension} $\dim_{\bfs{x}}V$ {\em of} $V$ {\em at} $\bfs{x}$ is the maximum of the dimensions
of the irreducible $\K$--components of $V$ containing $\bfs{x}$. If $I(V)=(F_1,\ldots,F_m)$, the tangent space $T_{\bfs{x}}V$ to $V$ at $\bfs{x}$ is the kernel in $\overline{\mathbb{F}}_q^{\,n}$ of the Jacobian matrix $(\partial F_i/\partial X_j)_{1\leq i\leq m,\,1\leq j\leq n}(\bfs{x})$. We have $\dim\mathcal{T}_{\bfs{x}}V\ge \dim_{\bfs{x}}V$ (see, e.g., \cite[page 94]{Shafarevich94}). The point ${\bfs{x}}$ is {\em regular} if $\dim\mathcal{T}_{\bfs{x}}V=\dim_{\bfs{x}}V$; otherwise, ${\bfs{x}}$ is called {\em singular}. The set  of singular points $\mathrm{Sing}(V)$ of $V$ is the {\em singular locus} of $V$; it is a closed $\K$--subvariety of $V$. A variety is called {\em nonsingular} if its singular locus is empty. For projective varieties, the concepts of tangent space, regular and singular point can be defined by considering an affine neighborhood of the point under consideration.

The {\em degree} $\deg V$ of an irreducible $\K$--variety $V$ is the maximum of $|V\cap L|$, where $L$ ranges over all affine linear subspaces (respectively, projective linear subspaces) over
$\overline{\mathbb{F}}_q$ of codimension $\dim V$ such that $V\cap L$ is finite. More generally,
following \cite{Heintz83}, if $V=\mathcal{C}_1\cup\cdots\cup \mathcal{C}_s$ is the decomposition
of $V$ into irreducible $\K$--components, we define the degree of $V$ as
$$\deg V:=\sum_{i=1}^s\deg \mathcal{C}_i.$$ 
The degree of a $\K$--hypersurface $V$ is the degree of a polynomial of minimal degree defining $V$.

\subsection{Rational points}
Let $\Pp^n(\fq)$ be the $n$--dimensional projective space over $\fq$ and $\A^n(\fq)$ the $n$--dimensional $\fq$--vector space $\fq^n$. For a projective variety $V\subset\Pp^n$ or an affine variety $V\subset\A^n$, we denote by $V(\fq)$ the set of $\fq$--rational points of $V$, namely $V(\fq):=V\cap \Pp^n(\fq)$ in the projective case and $V(\fq):=V\cap \A^n(\fq)$ in the affine case. For an affine variety $V$ of dimension $r$ and degree $\delta$, we have the following bound (see, e.g., \cite[Lemma 2.1]{MR2206396}):
\begin{equation*}\label{eq: upper bound -- affine gral}
|V(\fq)|\leq \delta\, q^r.
\end{equation*}

Our geometric estimates are based on the following result of Cafure and Matera.

\begin{theorem} \label{ toerema 2.1}\cite[Theorem 5.2]{MR2206396}
Let $H\subset\A^n$ be an absolutely irreducible hypersurface defined over $\fq$, of degree $d$, with $n\ge2$. Then
\[ \left|N-q^{n-1}\right| \le (d-1)(d-2)q^{n-3/2} + 5d^{13/3}q^{n-2},\]
where $N$ denotes the number of rational points of $H$.
\end{theorem}

\section{Generalized fully triangular equations}\label{sec:singular}

In this section, we consider generalized fully triangular polynomials as in equation \eqref{def: polinomio}, that is, polynomials of the form
\begin{equation*}
F=a_1T_1+\cdots+a_nT_n+a-bX_1\cdots X_n,
\end{equation*}
with $a_1,\ldots,a_n, a \in\mathbb F_q^*$, $b\in\mathbb F_q$, $T_i=X_1^{d_{1i}}\cdots X_i^{d_{ii}}$, and $d_{ji}\ge1$ for $1\le j\le i\le n$. Let $D = \max_{1\leq i\leq n} \deg T_i$. 

We assume throughout that if $T_n = X_1\cdots X_n$, then $a_n\neq b$, so that the terms $a_nT_n$ and $bX_1\cdots X_n$ do not cancel each other. Otherwise, $F= a_1T_1+\cdots+a_{n-1}T_{n-1}+a$ would be a generalized fully triangular polynomial in $n-1$ variables with $b=0$. Under this assumption, we have $D=\deg F$.

Our goal is to establish the following estimate, based on Theorem \ref{ toerema 2.1},
\[ \big |N(F)-q^{n-1} \big| \leq (D-1)(D-2)q^{n-3/2} +5D^{13/3}q^{n-2},\]
which holds as long as the hypersurface $H=V(F)$ is absolutely irreducible. In what follows, we obtain conditions that guarantee the absolute irreducibility of $H$.

\subsubsection*{The case $D=n$}
Observe that $D=n$ forces $\deg T_n=n$, that is, $d_{1n}=\cdots=d_{nn}=1$. Hence, in this case, $T_n=X_1\cdots X_n$ and
\[ F=a_1T_1+\cdots+a_{n-1}T_{n-1}+a+(a_n-b)\,X_1\cdots X_n.\]

\begin{proposition}\label{prop:D=n}
Assume that $n\ge 2$, $D=n$ and $a_n\ne b$. Then $F$ is absolutely irreducible. In particular, the hypersurface $H=V(F)\subset\mathbb{A}^n$ and its projective closure are absolutely irreducible. This holds in any characteristic.
\end{proposition}

\begin{proof}
Let $K:=\overline{\mathbb{F}}_q$. By the observation above, we may write
\[
F=A+B\,X_n,\quad A:=a_1T_1+\cdots+a_{n-1}T_{n-1}+a,\quad B:=(a_n-b)\,X_1\cdots X_{n-1},
\]
where $A,B\in K[X_1,\dots,X_{n-1}]$, because $T_1,\dots,T_{n-1}$ do not depend on $X_n$. Since $a_n\ne b$, we have $B\ne 0$, and therefore $\deg_{X_n}F=1$.

Suppose that $F=G_1G_2$ with $G_1,G_2\in K[X_1,\dots,X_n]$. Since $\deg_{X_n}G_1+\deg_{X_n}G_2=1$, one of the factors, say $G_1$, does not depend on $X_n$, and the other one has degree $1$ in $X_n$. Thus we may write $G_2=C+E\,X_n$ with $C,E\in K[X_1,\dots,X_{n-1}]$, and we obtain
\[
A+B\,X_n=G_1C+G_1E\,X_n .
\]
Setting $X_n=0$ in this identity, and taking into account that $A$, $B$, $G_1$, $C$ and $E$ do not depend on $X_n$, we get $A=G_1C$. Subtracting this from the previous identity yields $B\,X_n=G_1E\,X_n$, and hence $B=G_1E$. Therefore $G_1$ divides both $A$ and $B$ in $K[X_1,\dots,X_{n-1}]$. As $B$ is a nonzero constant times $X_1\cdots X_{n-1}$ and $K[X_1,\dots,X_{n-1}]$ is a unique factorization domain, we have $G_1=\mu\prod_{j\in J}X_j$ for some $\mu\in K^{*}$ and some $J\subseteq\{1,\dots,n-1\}$. If $J\neq\emptyset$, then $X_j$ divides $A$ for some $j\in J$, which is impossible since $A(0,\dots,0)=a\ne 0$. Hence $J=\emptyset$ and $G_1$ is a nonzero constant. This shows that $F$ is irreducible in $K[X_1,\dots,X_n]$, that is, $F$ is absolutely irreducible.

Consequently, $H=V(F)$ is absolutely irreducible, and so is its projective closure.
\end{proof}

\begin{comment}
Throughout this section, we assume that $n\geq 3$ and $p\nmid d_{ii}$ for every $1\leq i\leq n$.

\end{comment}

\begin{comment}
Denote by \text{$(A_1)$} the following assumptions: $n\geq 3$,
$a,a_1,\ldots,a_n\neq 0$, $a_n\neq b$, and $p\nmid d_{ii}$
for every $1\leq i\leq n$.
We assume throughout that assumptions \text{$(A_1)$} hold. We set $ I:=\{i:\deg T_i=D\}.$
\end{comment}

\subsection{Absolute irreducibility via singular points}
Recall that $D=\deg F$. Since $\deg T_i=d_{1i}+\cdots+d_{ii}\ge i$ for every $i$, we have $D\ge \deg T_n\ge n$. We consider the case $D>n$.

Throughout this subsection, we assume that $n\ge 3$ and $p\nmid d_{ii}$ for every $1\le i\le n$. We first analyze the singular locus of the affine hypersurface $H$.

\begin{proposition}\label{prop:affine-singular-locus-finite}
Let $H\subset \A^n$ be the hypersurface defined by the polynomial \eqref{def: polinomio}. Then
$\dim(\operatorname{Sing}(H))\leq 0.$
\end{proposition}

\begin{proof}
Note that $\operatorname{Sing}(H) \subset V\left(F,\frac{\partial F}{\partial X_1},\ldots,\frac{\partial F}{\partial X_n}\right)$. For $1\leq j\leq n$, set
$G_j:=X_j\frac{\partial F}{\partial X_j}.$

Since
$X_j\frac{\partial T_i}{\partial X_j}=d_{ji}T_i$
for $j\leq i$, whereas $T_i$ does not depend on $X_j$ for $j>i$, we have
\[
G_j=\sum_{i=j}^n d_{ji}a_iT_i-bX_1\cdots X_n.
\]

We first show that there exist elements $\lambda_1,\ldots,\lambda_n\in\mathbb F_q$ such that
\[
a_iT_i-\lambda_i bX_1\cdots X_n
\in(G_i,\ldots,G_n)
\]
for every $1\leq i\leq n$. Indeed, since
$G_n=d_{nn}a_nT_n-bX_1\cdots X_n$
and $d_{nn}\neq0$ in $\mathbb F_q$, we may take $\lambda_n=d_{nn}^{-1}$.
Assume inductively that $\lambda_{j+1},\ldots,\lambda_n$ have been
defined and that the corresponding relations hold. Subtracting suitable
multiples of these relations from $G_j$, we obtain
\[
d_{jj}a_jT_j-
\left(1-\sum_{i=j+1}^n d_{ji}\lambda_i\right)
bX_1\cdots X_n
\in(G_j,\ldots,G_n).
\]
Since $d_{jj}\neq0$ in $\mathbb F_q$, it follows that
$a_jT_j-\lambda_jbX_1\cdots X_n
\in(G_j,\ldots,G_n),$
where
$
\lambda_j=
d_{jj}^{-1}
\left(1-\sum_{i=j+1}^n d_{ji}\lambda_i\right).$
Proceeding recursively gives the required relations.

Put $\rho=\lambda_1+\cdots+\lambda_n-1$. Using the preceding relations to reduce $F$ modulo
$(G_1,\ldots,G_n)$, we obtain
$a+\rho bX_1\cdots X_n
\in(F,G_1,\ldots,G_n).$

If $b=0$, the preceding relation gives
$a\in(F,G_1,\ldots,G_n).$
Since $a\neq0$, the common zero set of these polynomials is empty.
Hence $\operatorname{Sing}(H)=\emptyset$.

Assume now that $b\neq0$. If $\rho=0$, the same argument gives
$a\in(F,G_1,\ldots,G_n),$
and again $\operatorname{Sing}(H) = \emptyset$.

Suppose therefore that $b\neq0$ and $\rho\neq0$. Let $\boldsymbol{P}=(x_1,\ldots,x_n)$ be a common zero of $F,G_1,\ldots,G_n$. Then
$x_1\cdots x_n=-\frac{a}{\rho b}\neq0$. Thus, all coordinates of $\boldsymbol{P}$ are nonzero. Moreover, evaluating the relations obtained above at $P$, we have $a_iT_i(\boldsymbol{P}) = \lambda_i b x_1\cdots x_n =
-\frac{\lambda_i a}{\rho}$. If $\lambda_i=0$ for some $i$, then $T_i(\boldsymbol{P})=0$, contradicting the fact that all coordinates of $\boldsymbol{P}$ are nonzero. Hence, unless the common zero set is empty, all the $\lambda_i$ are nonzero.

In the latter case, every common zero satisfies $T_i(\boldsymbol{P})=-\frac{\lambda_i a}{\rho a_i}\neq0, \,\, 1\leq i\leq n.$

Equivalently, its coordinates satisfy the triangular system
\[
x_1^{d_{11}}=t_1,\qquad
x_1^{d_{12}}x_2^{d_{22}}=t_2,\qquad
\ldots,\qquad
x_1^{d_{1n}}\cdots x_n^{d_{nn}}=t_n,
\]
for suitable nonzero elements $t_1,\ldots,t_n$ of
$\overline{\mathbb F}_q$.

The first equation has at most $d_{11}$ solutions for $x_1$. Once
$x_1,\ldots,x_{j-1}$ have been chosen, the $j$-th equation determines
$x_j$ through an equation of degree $d_{jj}$, and hence has at most
$d_{jj}$ solutions. Therefore the common zero set of $F,G_1,\ldots,G_n$ has at most $\prod_{i=1}^n d_{ii}$ points over $\overline{\mathbb F}_q$.

Finally, every singular point of $H$ is a common zero of
$F,G_1,\ldots,G_n$. Hence $\operatorname{Sing}(H)$ is finite and
\[
\bigl|\operatorname{Sing}(H)(\overline{\mathbb F}_q)\bigr|
\leq
\prod_{i=1}^n d_{ii}. \qedhere
\]
\end{proof}

Consider the embedding of $\A^n$ into the projective space $\Pp^n$
which assigns to any $\bfs{x}:=(x_1,\ldots, x_n)\in\A^n$ the point
$(1:x_1:\dots:x_n)\in\Pp^n$. Then the the projective closure
$\mathrm{pcl}(H)\subset\Pp^n$ of the image of $H$ under this
embedding in the Zariski topology of $\Pp^n$ is called the
projective closure of $H$. The points of $\mathrm{pcl}(H)$ lying
in the hyperplane $\{X_0=0\}$ are called the points of
$V$ at infinity.

It is well--known that $\mathrm{pcl} (H)$ is the $\fq$--variety of
$\mathbb{P}^n$ defined by the homogenization
$F^h\in\fq[X_0,\ldots,X_n]$ of the polynomial $F$, that is,
$\mathrm{pcl} (H)=V(F^h)$ with
$$F^h=\sum_{i=1}^n a_i T_iX_0^{D-\deg T_i}
  +aX_0^D
  -bX_1\cdots X_nX_0^{D-n}.$$

\noindent The singular locus of $\mathrm{pcl}(H)$ satisfies $\mathrm{Sing}(\mathrm{pcl}(H))\subset
  V\left(F^h, \frac{\partial F^h}{\partial X_0},\ldots, \frac{\partial F^h}{\partial X_n} \right)$.

Now we turn to the behavior of \(\mathrm{pcl}(H)\) at infinity, that is, we analyze the set of points lying in the hyperplane \(\{X_0 = 0\}\).

Let  $ I:=\{i:\deg T_i=D\}$, and \(i_0:=\min I\). Since \(i\ge i_0\)  and \(d_{ji}\ge1\) for every \(i\in I\),  each monomial \(T_i\)\ is divisible by \(X_1\cdots X_{i_0}\). With the further assumption that $\gcd\{T_i:i\in I\}=X_1\cdots X_{i_0}$, we have the following.

\begin{proposition}\label{lemma:infinity-D-greater-n}
With the hypotheses above, $\dim\bigl(\mathrm{Sing}(\mathrm{pcl}(H)) \cap \{X_0 = 0\}\bigr) \leq n - 3$ holds.
\end{proposition}

\begin{proof}
 Recall that
$F^h = \sum_{i=1}^{n} a_i T_i X_0^{D - \deg T_i} + aX_0^D
- bX_1 \cdots X_n X_0^{D-n}.$
Since $D > n$ and $D > \deg T_i$ for every $i \notin I$, all the terms of $F^h$
other than $\sum_{i \in I} a_iT_i$ are divisible by $X_0$, and this divisibility
is preserved under differentiation with respect to $X_1, \dots, X_n$.
Consequently,
$$F^h\big|_{X_0 = 0} = F_D: = \sum_{i \in I} a_i T_i, \qquad
\frac{\partial F^h}{\partial X_k}\bigg|_{X_0 = 0}
= \frac{\partial F_D}{\partial X_k} \quad (1 \leq k \leq n),$$
and therefore
$$\mathrm{Sing}(\mathrm{pcl}(H)) \cap \{X_0 = 0\} \subseteq
W := V\Bigl(F_D, \frac{\partial F_D}{\partial X_1}, \dots,
\frac{\partial F_D}{\partial X_n}\Bigr) \subset \mathbb{P}^{n-1}.$$
It thus suffices to prove that $\dim W \leq n-3$.

Now, write
$I = \{\alpha_1 < \alpha_2 < \cdots < \alpha_r\}$, so that $\alpha_1 = i_0$.  Since $g:=\gcd\{T_i:i\in I\}=X_1\cdots X_{i_0}$ we may write
$$F_D = g\,H_1, \qquad H_1 = \sum_{i \in I} a_i S_i,
\qquad S_i := \frac{T_i}{g}.$$
Note that $\deg H_1 = D - i_0 \geq 1$. Moreover, the monomials $S_i$, $i \in I$,
are pairwise distinct: indeed, $T_i$ involves the variable $X_i$ with a positive
exponent, while $T_{i'}$ does not for $i' < i$. In particular, no cancellation
occurs among the terms of $H_1$ when reducing modulo a variable.

 We decompose
$\mathbb{P}^{n-1} = A \cup \bigcup_{j=1}^{n} C_j \cup B$, where
\begin{align*}
A &:= \{\textbf{X} : X_k \neq 0 \ \text{for all } k\},\\
C_j &:= \{\textbf{X} : X_j = 0 \ \text{and } X_k \neq 0 \ \text{for } k \neq j\},\\
B &:= \{\textbf{X} : X_k = X_\ell = 0 \ \text{for some } k \neq \ell\},
\end{align*}
and we bound the dimension of $W \cap A$, $W \cap C_j$ and $W \cap B$
separately.

 Clearly
$W \cap B \subseteq \bigcup_{1 \leq k < \ell \leq n} \{X_k = X_\ell = 0\},$ is
a finite union of linear subvarieties of $\mathbb{P}^{n-1}$ of dimension $n-3$.
Hence $\dim(W \cap B) \leq n-3$.

Fix $j \in \{1, \dots, n\}$ and let
$\boldsymbol{P} \in W \cap C_j$. We claim that $H_1(\boldsymbol{P}) = 0$. We distinguish two subcases.
If $j \leq i_0$, then $X_j$ divides $g$, and
$\frac{\partial F_D}{\partial X_j}
= \frac{g}{X_j}\,H_1 + g\,\frac{\partial H_1}{\partial X_j}.$
Evaluating at $\boldsymbol{P}$, the second term vanishes because $g(\boldsymbol{P}) = 0$, while
$(g/X_j)(\boldsymbol{P}) = \displaystyle \prod_{k \leq i_0,\, k \neq j} x_k \neq 0$. Since
$\frac{\partial F_D}{\partial X_j}(\boldsymbol{P}) = 0$, we conclude that $H_1(\boldsymbol{P}) = 0$.
If $j > i_0$, then $g(\boldsymbol{P}) \neq 0$, and from $F_D(\boldsymbol{P}) = g(\boldsymbol{P})\,H_1(\boldsymbol{P}) = 0$ we
conclude again that $H_1(\boldsymbol{P}) = 0$.

Therefore $W \cap C_j \subseteq V(X_j, H_1)$. We now claim that $X_j \nmid H_1$. If $j \leq i_0$ and $X_j| H_1$, the degree of $g$ in $X_j$ should be greater than $1$, which contradicts $g=X_1\ldots X_{i_0}$. If $j > i_0$, the monomial $S_{i_0} = T_{i_0}/g$ is not divisible by $X_j$ and therefore, taking into account that $a_{i_0} \neq 0$, we obtain that $H_1$ is not divisible by $X_j$. Consequently, $V(X_j, H_1)$ is an intersection of two hypersurfaces of $\mathbb{P}^{n-1}$ without common components, and
$$\dim(W \cap C_j) \leq \dim V(X_j, H_1) \leq n - 3.$$

Suppose that there exists
$\boldsymbol{P} = (x_1 : \cdots : x_n) \in W \cap A$, and set $t_i := T_i(\boldsymbol{P})$ for $i \in I$.
Since all the coordinates of $\boldsymbol{P}$ are nonzero, we have $t_i \neq 0$ for every
$i \in I$. Denote by $m_{ki}$ the exponent of $X_k$ in $T_i$, that is,
$m_{ki} = d_{ki}$ if $k \leq i$ and $m_{ki} = 0$ otherwise. From the identity
$X_k \frac{\partial T_i}{\partial X_k} = m_{ki}\,T_i$ and the equations
$\frac{\partial F_D}{\partial X_k}(\boldsymbol{P}) = 0$, multiplying by $X_k$ we obtain
$$\sum_{i \in I} a_i\, m_{ki}\, t_i = 0, \qquad k = 1, \dots, n.$$
Consider the $r$ equations corresponding to the indices
$k = \alpha_1, \dots, \alpha_r$. The associated coefficient matrix is
$$N' := \bigl(a_{\alpha_u}\, m_{\alpha_s, \alpha_u}\bigr)_{1 \leq s, u \leq r},$$
and since $m_{\alpha_s, \alpha_u} = d_{\alpha_s \alpha_u}$ if $s \leq u$ and
$m_{\alpha_s, \alpha_u} = 0$ if $s > u$, the matrix $N'$ is upper triangular
with diagonal entries $a_{\alpha_s} d_{\alpha_s\alpha_s}$.
%Since $d_{ji}\geq 1$ for $1 \leq j, i \leq n$ and $a_i \neq 0$ for $1 \leq j \leq n$,
Since $a_{\alpha_s}\neq 0$ and, $p\nmid d_{\alpha_s\alpha_s}$ for every $s$, all diagonal entries of $N'$ are nonzero. Hence we have that 
$\det(N') = \prod_{s=1}^{r} a_{\alpha_s}\, d_{\alpha_s \alpha_s} \neq 0.$
Hence the homogeneous system
$N'(t_{\alpha_1}, \dots, t_{\alpha_r})^{\mathsf T} = \boldsymbol{0} $ admits only the trivial
solution, that is, $t_i = 0$ for every $i \in I$, contradicting $t_i \neq 0$.
Therefore $W \cap A = \emptyset$.
Finally, we conclude that
$\dim\bigl(\mathrm{Sing}(\mathrm{pcl}(H)) \cap \{X_0 = 0\}\bigr)
\leq \dim W \leq n - 3.$
\end{proof}

With the previous propositions, we can establish the absolute irreducibility of $H$ in the case $D>n$.

\begin{theorem} \label{pcl V absolutamente irreducible} 
Suppose $n\ge 3$, $p\nmid d_{ii}$ for $1\le i\le n$, $D>n$ and $\gcd\{T_i:i\in I\}=X_1\cdots X_{i_0}$. Then the hypersurfaces $\operatorname{pcl}(H)$ and $H$ are absolutely irreducible.

\end{theorem}

\begin{proof}
By Propositions \ref{prop:affine-singular-locus-finite}, and \ref{lemma:infinity-D-greater-n}, the singular locus of $\mathrm{pcl}(H)$ has dimension at most $n-3$.

We now prove that $\mathrm{pcl}(H)$ is absolutely irreducible. Observe that 
$H$ is absolutely irreducible if and only if $\mathrm{pcl}(H)$ is absolutely 
irreducible. Suppose that $\mathrm{pcl}(H)$ is not absolutely irreducible. 
Then it has a nontrivial decomposition into absolutely irreducible components:
\[
\mathrm{pcl}(H) = \mathcal{C}_1 \cup \cdots \cup \mathcal{C}_s, \qquad s \ge 2,
\]
where $\mathcal{C}_1, \dots, \mathcal{C}_s$ are projective hypersurfaces in 
$\mathbb{P}^n$. Since $\mathcal{C}_i \cap \mathcal{C}_j \neq \emptyset$ and 
$\mathcal{C}_i, \mathcal{C}_j$ are absolutely irreducible hypersurfaces, we 
have $\dim(\mathcal{C}_i \cap \mathcal{C}_j) = n-2$.

On the other hand, $\mathcal{C}_i \cap \mathcal{C}_j \subset 
\mathrm{Sing}(\mathrm{pcl}(H))$ for any $i \neq j$, which implies 
$\dim \mathrm{Sing}(\mathrm{pcl}(H)) \ge n-2$. This contradicts the bound 
$\dim \mathrm{Sing}(\mathrm{pcl}(H)) \le n-3$ obtained above. Therefore 
$\mathrm{pcl}(H)$ is absolutely irreducible, and consequently so is $H$.
\end{proof}

%------------------------------------------------------------
\subsection{Absolute irreducibility via Newton polytopes}\label{sec:polytopes}
%------------------------------------------------------------

Let \(K\) be a field and let \(g=\sum_{\alpha}c_{\alpha}X^{\alpha}\in K[X_1,\ldots,X_n]\), where \(\alpha=(\alpha_1,\ldots,\alpha_n)\in\mathbb{Z}_{\geq 0}^n\) and \(X^\alpha=X_1^{\alpha_1}\cdots X_n^{\alpha_n}\). The \textbf{support} of \(g\) is the set \(\operatorname{Supp}(g)=\{\alpha:c_\alpha\neq 0\}\), and its \textbf{Newton polytope} is defined as \(P_g=\operatorname{conv}(\operatorname{Supp}(g))\subseteq\mathbb{R}^n\), where \(\operatorname{conv}\) denotes the convex hull. A polytope is called \textbf{integral} if all its vertices have integer coordinates. Given two subsets \(A,B\subseteq\mathbb{R}^n\), their \textbf{Minkowski sum} is defined by \(A+B=\{a+b:a\in A,\ b\in B\}\). An integral polytope \(P\) is said to be \textbf{integrally indecomposable} if it cannot be expressed as \(P=A+B\), where \(A\) and \(B\) are integral polytopes, each containing at least two points.

In this section, we obtain conditions for absolute irreducibility based on the following criterion (see, for instance, \cite{MR1816701}).

\begin{proposition}\label{prop:polytope_irred}
    Let $\mathbb{F}$ be any field and let $g \in \mathbb F[X_1,\cdots,X_n]$ be a nonzero polynomial not divisible by any $X_i$. If the Newton polytope of $g$ is integrally indecomposable, then $g$ is absolutely irreducible over $\mathbb F$. 
\end{proposition}

The following result follows from  \cite[Theorems 4.2 and 4.11]{MR1816701} .

\begin{theorem}\label{prop:newton-irr} 
Suppose $n\geq 2$ and one of the following holds:
\begin{enumerate}[\normalfont (i)]
\item $b=0$ and $\gcd\{d_{ji}:1\leq j\leq i\leq n\}=1$; 
\item $b \neq 0$, $\gcd\{d_{ji}:1\leq j\leq i\leq n-1\}=1$ and there exist nonnegative real numbers $\lambda_1, \dots, \lambda_n$ such that 
    \[\sum_{i=1}^n \lambda_i \leq 1 \qquad \text{ and }\qquad \sum_{j=i}^n \lambda_j d_{ij} =1 \text{ for }i=1,\dots,n.\]
    \end{enumerate}
    Then the polynomial $F$ is absolutely irreducible.
\end{theorem}

\begin{proof}
For $b=0$, the exponent vectors of $F$ are
$\boldsymbol{0},\boldsymbol{v}_1,\ldots,\boldsymbol{v}_n$, where 
\[
\boldsymbol{v}_i=(d_{1i},\ldots,d_{ii},0,\ldots,0).
\]
Since the matrix whose rows are the $\boldsymbol{v}_i$ is triangular with positive diagonal entries, the vectors $\boldsymbol{v}_1,\ldots,\boldsymbol{v}_n$ are linearly independent. Hence $P_F= \operatorname{conv}(\boldsymbol{0},\boldsymbol{v}_1,\ldots,\boldsymbol{v}_n)$ is an $n$-dimensional lattice simplex. 

Consider $Q=\operatorname{conv}(\boldsymbol{0}, \boldsymbol{v}_1, \ldots,\boldsymbol{v}_{n-1})$; then $0, \boldsymbol{v}_1, \dots, \boldsymbol{v}_{n-1}$ are the vertices of $Q$, and $Q$ is contained in the hyperplane $\mathcal{H} = \operatorname{span}_{\mathbb R}(\boldsymbol{v}_1,\ldots,\boldsymbol{v}_{n-1}) = \{X_n=0\}$, whereas $\boldsymbol{v}_n\notin \mathcal{H}$. By \cite[Theorem 4.2]{MR1816701}, $P_F = \operatorname{conv}(Q,\boldsymbol{v}_n)$ is integrally indecomposable if and only if the greatest common divisor of all the coordinates of $\boldsymbol{v}_n, \boldsymbol{v}_n-\boldsymbol{v}_1, \ldots, \boldsymbol{v}_n-\boldsymbol{v}_{n-1}$ is equal to $1$. Now, we have that
\[ \gcd(\boldsymbol{v}_n,\boldsymbol{v}_n-\boldsymbol{v}_1,\ldots,\boldsymbol{v}_n-\boldsymbol{v}_{n-1}) = \gcd(\boldsymbol{v}_n,\boldsymbol{v}_1,\ldots,\boldsymbol{v}_{n-1}), \]
where we use the notation from \cite{MR1816701}, and the gcd of vectors means the gcd of all their coordinates. Thus this gcd is precisely
\[ \gcd\{d_{ji}:1\leq j\leq i\leq n\}, \]
which is $1$ by assumption. Hence $P_F$ is integrally indecomposable.

Finally, $F$ is not divisible by any $X_j$, since its constant term $a$ is nonzero. Therefore, Proposition~\ref{prop:polytope_irred} implies that $F$ is absolutely irreducible.

Now we consider $b\neq 0$. Let the vectors $\boldsymbol{v}_i$, $Q$ and $\mathcal{H}$ be as above. Assuming $\gcd\{d_{ji}:1\leq j\leq i\leq n-1\}=1$, we can argue that $Q$ is integrally indecomposable using the same reasoning as applied to $P_F$ in the case $b=0$. The existence of $\lambda_1, \dots, \lambda_n$ satisfying the conditions in (ii) guaranties that the exponent vector $\bfs{1}=(1,\dots, 1)$ lies in the polytope $\operatorname{conv}(Q,\boldsymbol{v}_n)$. By \cite[Theorem 4.11]{MR1816701}, the polytope $P_F = \operatorname{conv}(0,\boldsymbol{v}_1, \dots, \boldsymbol{v}_n,1) = \operatorname{conv}(\{\boldsymbol{v}_n, \bfs{1}\},Q)$ is integrally indecomposable. 

Since $F$ is not divisible by any $X_j$, Proposition~\ref{prop:polytope_irred} implies that $F$ is absolutely irreducible.
\end{proof}

It is worth observing that, in the case $b=0$, the conditions in Proposition~\ref{lemma:infinity-D-greater-n} imply that $\gcd\{d_{ji}:1\leq j\leq i\leq n\}=1$. Thus the Newton-polytope condition is weaker in this case.

Note that the gcd in (ii) does not involve the exponents $d_{1n}, \dots, d_{nn}$. The condition involving $\lambda_1, \dots, \lambda_n$ ensures that the vector $\boldsymbol{1}$ is in the polytope $\operatorname{conv}(0,\boldsymbol{v}_1,\dots,\boldsymbol{v}_n)$. 

\subsection{Estimates on the number of rational points of generalized fully triangular equations}

We are now ready to establish the estimate for $N(F)$, for the generalized fully triangular polynomial from \eqref{def: polinomio}
\begin{equation*}
F=a_1T_1 + \cdots + a_n T_n + a - b X_1 \cdots X_n,
\end{equation*}
with $a_1,\ldots,a_n, a \in\mathbb F_q^*$, $b\in\mathbb F_q$, $T_i=X_1^{d_{1i}}\cdots X_i^{d_{ii}}$, and $d_{ji}\ge1$ for $1\le j\le i\le n$. Recall that $D=\deg F$, $I:=\{i:\deg T_i=D\}$, and \(i_0:=\min I\).

\begin{theorem} \label{prop:bound-H}
Let \(n\ge 2\), and let \(F\) be as in~(1.1).
Assume that one of the following conditions holds:
\begin{enumerate}[{\normalfont (i)}]
\item \(D=n\) and \(a_n\ne b\).

\item \(D>n\), \(n\ge 3\), \(p\nmid d_{ii}\) for
every \(1\le i\le n\), and
$\gcd\{T_i:i\in I\}=X_1\cdots X_{i_0}$,
where $I:=\{i:\deg T_i=D\}$ and $ i_0:=\min I.$

\item \(b=0\) and
\(\gcd\{d_{ji}:1\le j\le i\le n\}=1\).

\item \(b\ne 0\),
\(\gcd\{d_{ji}:1\le j\le i\le n-1\}=1\), and there exist
nonnegative real numbers \(\lambda_1,\ldots,\lambda_n\) such that
\[
\sum_{j=1}^n\lambda_j\le 1
\qquad\text{and}\qquad
\sum_{j=i}^n\lambda_jd_{ij}=1
\quad\text{for every }1\le i\le n.
\]
\end{enumerate}
Then
\[
\bigl|N(F)-q^{n-1}\bigr|
\le (D-1)(D-2)q^{n-3/2}+5D^{13/3}q^{n-2}.
\]
\end{theorem}

\begin{proof}
The absolute irreducibility of \(F\) follows from Proposition~\ref{prop:D=n} in case~\textup{(i)}, from Theorem~\ref{pcl V absolutamente irreducible} in case~\textup{(ii)}, and from Theorem~\ref{prop:newton-irr} in cases~\textup{(iii)} and~\textup{(iv)}.
Applying Theorem~\ref{ toerema 2.1} to \(V(F)\) gives the stated estimate.
\end{proof}

\begin{corollary}\label{cor:simplified}
Assume that the hypotheses of Theorem~\ref{prop:bound-H} hold. Then $\big|\,N(F) - q^{n-1}\,\big| \;\le\; 6\,D^{13/3}\,q^{n-3/2}$.
\end{corollary}

\begin{proof}
By Theorem~\ref{prop:bound-H},
\[
\big|\,N(F)-q^{n-1}\,\big| \;\le\; q^{n-2}\Big[(D-1)(D-2)\,q^{1/2}+5\,D^{13/3}\Big].
\]
Since $D \geq 1$, we have $(D-1)(D-2) \le D^2 \le D^{13/3}$, so
\[
(D-1)(D-2)\,q^{1/2} \;\le\; D^{13/3}\,q^{1/2}.
\]
Moreover we have $q^{1/2}\ge 1$, hence
$5\,D^{13/3} \;\le\; 5\,D^{13/3}\,q^{1/2}.$

Adding both inequalities,
$$
(D-1)(D-2)\,q^{1/2}+5\,D^{13/3} \;\le\; 6\,D^{13/3}\,q^{1/2},
$$
and the claim follows.
\end{proof}

%%%%%%%%%%%%%%%%%%%%%%%%%%%%%%%%%%%%%%%%%%%%%%%
%%%%%%%%%%%%%%%%%%%%%%%%%%%%%%%%%%%%%%%%%%%%%%%
% NUMBER OF SOLUTIONS WITH NONZERO COORDINATES

We now obtain a lower bound for the number $N^*(F)$ of solutions to equation $F=0$ with nonzero coordinates. Let $F_k$ denote the polynomial $F_k = a_1T_1 + \cdots + a_kT_k +a \in \mathbb{F}_q[X_1, \dots, X_k]$, for $1 \leq k \leq n-1$. 

\begin{proposition}
    If $F_k$ is absolutely irreducible for each $1\leq k \leq n-1$, then 
    \begin{align*}
        \left| N^*(F) - q^{n-1} \right| \leq & (n-1)(D-1)(D-2)q^{n-3/2} + \\
        & \left(5(n-1)D^{13/3}+D+(n-2)\right)q^{n-2}.
    \end{align*}
\end{proposition}

\begin{proof}
    Write $N=N(F)$ and $N^*=N^*(F)$. Also, let $N_k = |\{ \bfs{x} \in \mathbb{F}_q^k : F_k(\bfs{x}) =0\}|$ and $N_k^* = |\{ \bfs{x} \in (\mathbb{F}_q^*)^k : F_k(\bfs{x}) =0\}|$. 

    First, since $a\neq 0$, every solution of $F=0$ and $F_1=0$ satisfies $x_1\neq 0$. Therefore $N_1=N_1^*$.
    
    Observe that the number of solutions $\bfs{x} = (x_1,\dots,x_n)$ of $F=0$ where the first zero coordinate is $x_{k+1}$ is equal to $N_k^*q^{n-k-1}$. Hence,
    \[N-N^* = \sum_{k=1}^{n-1} N_k^*q^{n-k-1}.\]

    A similar identity holds for the number of solutions of $F_k=0$ with at least one zero coordinate, which gives
    \[ N_k-N_k^* = N_1^*q^{k-2} + \cdots + N_{k-2}^*q + N_{k-1}^*.\]
    
Now we show by induction that 
\begin{equation}\label{eqnkstar} N_k^* = N_k - \sum_{j=1}^{k-1}
(q-1)^{k-j-1}N_j \end{equation}

Since $N_2=N_2^* + N_1^*$ and $N_1^* = N_1$, it follows that $N_2^*=N_2-N_1$, and the \eqref{eqnkstar} holds. 

Now assume it holds for $2,\dots, k-1$. Then
\begin{align*}
    N_k^* & = N_k - \sum_{j=1}^{k-1} N_j^*q^{k-j-1} \\
    & = N_k - \sum_{j=1}^{k-1} q^{k-j-1} \left( N_j - \sum_{i=1}^{j-1} (q-1)^{j-i-1}N_i\right) \\
    & = N_k - \sum_{j=1}^{k-1} q^{k-j-1}N_j + \sum_{j=1}^{k-1} \sum_{i=1}^{j-1} q^{k-j-1}(q-1)^{j-i-1}N_i
\end{align*}
The coefficient of $N_i$ in the last identity is
\begin{align*}
    -q^{k-i-1} + \sum_{j=i+1}^{k-1} q^{k-j-1}(q-1)^{j-i-1} & = -q^{k-i-1} + \sum_{j=0}^{k-i-2} q^{k-i-2-j}(q-1)^{j} \\
     & = -q^{k-i-1} + \dfrac{q^{k-i-1} - (q-1)^{k-i-1}}{q-(q-1)} \\ & = -(q-1)^{k-i-1},
\end{align*}
hence \eqref{eqnkstar} holds.

Consequently, 
\begin{equation}\label{eq:Nstar} N^* = N - \sum_{k=1}^{n-1} (q-1)^{n-k-1}N_k. \end{equation}

Now, applying the estimate in Theorem~\ref{prop:bound-H}, and since the degree $D$ is an upper bound for the degree of each $F_k$, we obtain
\[
N\geq q^{n-1}
-(D-1)(D-2)q^{n-3/2}
-5D^{13/3}q^{n-2},
\]
and, for $2\leq j\leq n-1$,
\[
N_j\leq q^{j-1}
+(D-1)(D-2)q^{j-3/2}
+5D^{13/3}q^{j-2}.
\]

Substituting these estimates into \eqref{eq:Nstar}, and using
$N_1\leq d_{11} \leq D$, we get
\begin{align*}
N^*\geq {}&
q^{n-1}
-(D-1)(D-2)q^{n-3/2}
-5D^{13/3}q^{n-2}
-D(q-1)^{n-2}
\\
&-\sum_{j=2}^{n-1}(q-1)^{n-j-1}
\bigg(
q^{j-1}
+(D-1)(D-2)q^{j-3/2}
+5D^{13/3}q^{j-2}
\bigg).
\end{align*}

We now use the identity
\[
q^{n-1}
-\sum_{j=2}^{n-1}(q-1)^{n-j-1}q^{j-1}
=
q(q-1)^{n-2},
\]
together with $(q-1)^r\leq q^r$, to obtain
\begin{align*}
N^*\geq {}&
(q-D)(q-1)^{n-2}
-(D-1)(D-2)q^{n-3/2}
-5D^{13/3}q^{n-2}
\\
&-(n-2)(D-1)(D-2)q^{n-5/2}
-5(n-2)D^{13/3}q^{n-3}.
\end{align*}

Since $q\geq 1$, we can further estimate $q^{n-5/2}\leq q^{n-3/2}$ and $q^{n-3}\leq q^{n-2}$. Hence
\begin{equation*}
\begin{split}
N^*\geq {}&
(q-D)(q-1)^{n-2}
-(n-1)(D-1)(D-2)q^{n-3/2}
\\
&-5(n-1)D^{13/3}q^{n-2}.
\end{split}
\end{equation*}

To obtain a simpler lower bound, we observe that
\[
(q-D)(q-1)^{n-2}
\geq q^{n-1}-(D+n-2)q^{n-2}.
\]
Indeed, this follows from $q(q-1)^{n-2}
\geq q^{n-1}-(n-2)q^{n-2}$ and $D(q-1)^{n-2}\leq D q^{n-2}$. We then have
\begin{align*}
N^* - q^{n-1} \geq & -(n-1)(D-1)(D-2)q^{n-3/2} \\ & -\left(5(n-1)D^{13/3}+D+(n-2)\right)q^{n-2}.
\end{align*}

On the other hand, $N^* \leq N$, and by Theorem~\ref{prop:bound-H},
\[N^* - q^{n-1} \leq (D-1)(D-2)q^{n-3/2} +5D^{13/3}q^{n-2}.\]
Since $n\geq 2$, we have $(n-1)(D-1)(D-2) \geq (D-1)(D-2)$, and $5 (n-1) D^{13/3} +D+n-2 \geq 5D^{13/3}$, hence
\begin{align*}
    N^* -q^{n-1} \leq & (n-1)(D-1)(D-2)q^{n-3/2} +\\ & \left(5(n-1)D^{13/3}+D+(n-2)\right)q^{n-2}. \qedhere
\end{align*}
\end{proof}

\begin{remark}\label{rem:conditions-for-fk}
In the proof of the previous Proposition, the estimates must be established for every
truncation $F_k$. Thus, the hypotheses of Theorem~\ref{prop:bound-H} must be verified, or replaced by suitable hypotheses, for
each $F_k$, $1\leq k\leq n-1$. Notice that a condition being satisfied by $F$ does not automatically imply the corresponding condition for all $F_k$. 
\end{remark}

Finally, we point out that the Newton polytope criterion also provides absolute irreducibility in the case $n=2$, allowing us to obtain an estimate for plane curves. Indeed, 
once the absolute irreducibility of \(F\) has been established, we apply Weil’s bound for affine plane curves to \(V(F)\).

\begin{proposition} \label{para curvas}
    Let $F=a_1X_1^{d_{11}} + a_2 X_1^{d_{12}} X_2^{d_{22}} + a - b X_1X_2 \in \mathbb{F}_q[X_1,X_2]$ with $a,a_1,a_2 \in \mathbb{F}_q^*$ and $b\in \mathbb{F}_q$. Suppose that one of the following conditions is satisfied:
    \begin{enumerate}[\normalfont (i)]
        \item $b=0$ and $\gcd(d_{11},d_{12},d_{22})=1$;
        \item $b\neq 0$, $\gcd(d_{12} - d_{11}, d_{22})=1$ and $d_{22}>1$.
    \end{enumerate}
    Then 
    \begin{equation} \label{weil}
\left|N(F)-q\right| \leq (D-1)(D-2)\sqrt{q} +D+1.
\end{equation}
\end{proposition}

\begin{proof}
    If $F$ satisfies condition (i), then by Theorem~\ref{prop:newton-irr} $F$ is absolutely irreducible.

    We now show that conditions (ii) imply the absolute irreducibility of $F$. For that, we again use \cite[Theorem 4.11]{MR1816701}, but in this case we let $Q= \operatorname{conv}(\boldsymbol{v}_1,\boldsymbol{v}_2)$. From \cite[Corollary 4.3]{MR1816701}, $Q$  is integrally indecomposable since $\gcd(d_{12}-d_{11},d_{22})=1$ holds.
    We claim that there exists a point $\boldsymbol{v}\in\mathbb R^2$, outside the line containing $Q$, such that both \((0,0)\) and \((1,1)\) belong to $\operatorname{conv}(\boldsymbol{v},Q)$. Indeed, take $\boldsymbol{v}=(-M,0)$, where $M>0$ is sufficiently large. Since \(d_{11}>0\), the origin belongs to the segment joining \(\boldsymbol{v}\) and \(\boldsymbol{v}_1\). Moreover, the intersection of the triangle \(\operatorname{conv}(\boldsymbol{v},Q)\) with the line $y=1$ is a segment whose endpoints have first coordinates
    \[
\frac{d_{12}-(d_{22}-1)M}{d_{22}}
\quad\text{and}\quad
\frac{(d_{22}-1)d_{11}+d_{12}}{d_{22}}.
\]

Since $d_{22}>1$, the first quantity is at most $1$ for sufficiently large \(M\), while the second is at least \(1\), because \(d_{11},d_{12}\geq 1\). Thus \((1,1)\in\operatorname{conv}(\boldsymbol{v},Q)\), as claimed. Hence, by \cite[Theorem 4.11]{MR1816701}, $\operatorname{conv}(S,Q)$ is integrally indecomposable,  where $S=\{(0,0),(1,1)\}$. Then $F$ is absolutely irreducible.

 By Weil's estimate for affine plane curves (see \cite[Eq. (1)]{MR2206396}), the proposition follows. 
\end{proof}

For $n=2$ and $b\ne 0$, the hypotheses of Theorem~\ref{prop:newton-irr}(ii) reduce to $d_{11}=1$ and $d_{12}\le d_{22}$. The bound~\eqref{weil} also holds under these hypotheses, since they establish the absolute irreducibility of $F$. We give different conditions in Proposition~\ref{para curvas}(ii) to avoid the restriction $d_{11}=1$. The two sets of  conditions are incomparable. For instance, the exponent triple $(d_{11},d_{12},d_{22})=(1,1,2)$ satisfies the hypotheses of Theorem~\ref{prop:newton-irr}(ii) only, whereas $(2,1,2)$ satisfies those of Proposition~\ref{para curvas}(ii) only.

%------------------------------------------------------

\section{Generalized Markoff-Hurwitz equations} \label{Hurwitz}

In this section, we study generalized Markoff--Hurwitz-type polynomials defined by
\[
G=a_1X_1^{e_1}+\cdots+a_nX_n^{e_n}
+a-bX_1^{w_1}\cdots X_n^{w_n},
\]
where \(a_1,\dots,a_n,a,b\in\mathbb F_q^*\) and
\(e_i,w_i\geq 1\) for \(1\leq i\leq n\). We set \(E=\deg G\).

\begin{proposition}
Suppose that \(n\geq 3\). If there exist distinct indices \(i,j\)
such that \(e_i>w_i\) and \(p\nmid e_j\), then \(G\) is absolutely
irreducible.
\end{proposition}

\begin{proof}
After reordering the variables, we may assume that \(i=1\) and
\(j=2\). Consider the specialization
\(P(X_1,X_2)=G(X_1,X_2,0,\ldots,0)
=a_1X_1^{e_1}+a_2X_2^{e_2}+a\).
We first show that \(P\) is absolutely irreducible.

Let \(h(X_2)=a_2X_2^{e_2}+a\in\overline{\mathbb F}_q[X_2]\).
Since \(p\nmid e_2\) and \(a,a_2\neq 0\), every root of \(h\) in
\(\overline{\mathbb F}_q\) is simple. Indeed, if \(\alpha\) is a
root of \(h\), then \(\alpha\neq 0\) and
\(h'(\alpha)=e_2a_2\alpha^{e_2-1}\neq 0\).
Thus, there exists \(\alpha\in\overline{\mathbb F}_q\) such that
\(X_2-\alpha\) divides \(h\), but \((X_2-\alpha)^2\) does not
divide \(h\).

It follows from Eisenstein's criterion, applied to
\(P(X_1,X_2)=a_1X_1^{e_1}+h(X_2)\) as a polynomial in \(X_1\)
over \(\overline{\mathbb F}_q[X_2]\), that \(P\) is irreducible
in \(\overline{\mathbb F}_q(X_2)[X_1]\). Since \(P\) is primitive
as a polynomial in \(X_1\), Gauss's lemma implies that it is
irreducible in \(\overline{\mathbb F}_q[X_1,X_2]\).

Now suppose, by contradiction, that \(G=G_1G_2\) for some
nonconstant polynomials
\(G_1,G_2\in\overline{\mathbb F}_q[X_1,\ldots,X_n]\).
Since
\[
G_1(X_1,X_2,0,\ldots,0)G_2(X_1,X_2,0,\ldots,0)
=P(X_1,X_2)
\]
and \(P\) is irreducible, one of these two specializations must be
a nonzero constant. Without loss of generality, assume that
\(G_1(X_1,X_2,0,\ldots,0)=c\) for some
\(c\in\overline{\mathbb F}_q^*\).

On the other hand, since \(e_1>w_1\), the leading coefficient \(\operatorname{lc}_{X_1}(G)\) of
\(G\), regarded as a polynomial in \(X_1\) over
\(\overline{\mathbb F}_q[X_2,\ldots,X_n]\), is \(a_1\).
Thus,
\(\operatorname{lc}_{X_1}(G_1)
\operatorname{lc}_{X_1}(G_2)=a_1\).
Consequently, both leading coefficients are nonzero constants.
In particular, specialization at \(X_3=\cdots=X_n=0\) preserves
the degree in \(X_1\) of \(G_1\). Since its specialization is
constant, we obtain \(\deg_{X_1}(G_1)=0\).

Hence \(G_1\in\overline{\mathbb F}_q[X_2,\ldots,X_n]\), and
therefore
\(G_1=\operatorname{lc}_{X_1}(G_1)\in\overline{\mathbb F}_q^*\),
a contradiction. We conclude that \(G\) is absolutely irreducible.
\end{proof}

\begin{theorem}\label{thm: estimateG}
Let \(G\) be as above, with \(n\geq 3\), and suppose that there
exist distinct indices \(i,j\) such that \(e_i>w_i\) and
\(p\nmid e_j\). Then
\[
\big|N(G)-q^{n-1}\big|
\leq (E-1)(E-2)q^{n-3/2}
+5E^{13/3}q^{n-2}.
\]
\end{theorem}

The proposition ensures that \(G\) is absolutely irreducible.
The stated estimate then follows from the Cafure--Matera bound
for the number of rational points on an absolutely irreducible
affine hypersurface (see, Theorem \ref{ toerema 2.1}). As in Theorem~\ref{prop:bound-H}, the proof
consists in applying that estimate to \(G\), with degree \(E\),
and is therefore omitted.

In the particular case where all the exponents of the diagonal
monomials are equal, our estimate for generalized
Markoff--Hurwitz--type equations can be improved. This follows from
Theorem 4.5 of \cite{MR4142162}, which
provides the following bound.

\begin{proposition}\label{perez-privitelli}
Let $G=a_1X_1^e+\cdots+a_nX_n^e+a
-bX_1^{w_1}\cdots X_n^{w_n}
\in\mathbb F_q[X_1,\ldots,X_n],$
where $n\geq 3$, $e\geq 2$, $a,b\in\mathbb F_q$,
$a_1,\ldots,a_n\in\mathbb F_q^*$,
$\operatorname{char}(\mathbb F_q)\nmid e$, and
$w_1+\cdots+w_n<e$. Then
\[
\left|N(G)-q^{n-1}\right|
\leq q^{(n-1)/2}
\left(2(e-1)^{n-1}q^{1/2}+6(e+2)^n\right),
\]
where $N(G)$ denotes the number of $\mathbb F_q$--rational
zeros of $G$.
\end{proposition}

In the next section, we use the notion of $*$--equivalence from \cite{MR4673988} to extend the bound above to generalized fully triangular polynomials, as well as generalized Markoff--Hurwitz polynomials with distinct exponents, as long as the exponent satisfy some arithmetic conditions.  

\section{Point estimates via total $*$--equivalence} \label{sect:starequiv}
\subsection{Criteria for total $*$--equivalence}
We recall the notion of $*$--equivalence introduced in \cite{MR4673988}. Let $f = \sum_{j=1}^{m} a_j X^{D_j} \in \mathbb{F}_q[X_1,\ldots,X_n]$, where $D_j=(d_{1j},\ldots,d_{nj})^T$. We denote by $\widetilde{D}_f$ the augmented degree matrix associated with $f$ defined by 
\[
\widetilde{D}_f=
\begin{pmatrix}
1 & \cdots & 1\\
d_{11} & \cdots & d_{1m}\\
\vdots & & \vdots\\
d_{n1} & \cdots & d_{nm}
\end{pmatrix}.
\]

Two polynomials $f=\sum_{j=1}^{m} a_j X^{D_j}$ and $g=\sum_{j=1}^{m} a_j X^{D'_j}$ are said to be \emph{$*$--equivalent} if they have the same coefficient vector $(a_1,\ldots,a_m)$ and the congruences $\widetilde{D}_f v^T\equiv 0 \pmod{q-1}$ and $\widetilde{D}_g v^T\equiv 0 \pmod{q-1}$ have the same set of solutions.

As observed in \cite{MR4673988}, if $f=\sum_{j=1}^{m} a_j X^{D_j}$ and $g=\sum_{j=1}^{m} a_j X^{E_j}$ are two polynomials with the same coefficient vector, and there exists $M\in GL_{n+1}(\mathbb Z_{q-1})$ such that $M \widetilde{D}_g \equiv \widetilde{D}_f \pmod{q-1}$, then $f$ and $g$ are $*$--equivalent.

It follows from \cite[Lemma 1]{MR4673988} that if $f$ and $g$ are $*$--equivalent, then $N^*(f)=N^*(g)$, that is, they have the same number of zeros over $(\mathbb{F}_q^*)^n$.

For each $1\leq k\leq n$, define $f_k(X_1,\ldots,X_k) = f(X_1,\ldots,X_k,0,\ldots,0)$, and analogously $g_k(X_1,\ldots,X_k) = g(X_1,\ldots,X_k,0,\ldots,0)$.

We say that $f$ and $g$ are \emph{totally $*$--equivalent} if $f_k$ and $g_k$ are $*$--equivalent for every $1\leq k\leq n$. In general, $f$ being $*$--equivalent to $g$ does not imply that $f_k$ is $*$--equivalent to $g_k$ for every $k$.

We now provide a sufficient condition for a generalized fully triangular polynomial to be $*$--equivalent to a polynomial whose triangular part is replaced by a diagonal one.

\begin{theorem}\label{equivalent}
Let $F=
a_1X_1^{d_{11}}
+a_2X_1^{d_{12}}X_2^{d_{22}}
+\cdots
+a_nX_1^{d_{1n}}\cdots X_n^{d_{nn}}
+a-bX_1\cdots X_n,$
where  $d_{ij}\ge 1$.
Let $e_1,\ldots,e_n$ be positive integers such that, for every $j=1,\ldots,n$,
\begin{enumerate}[\normalfont (1)]
    \item there exists a unit $m_{jj}\in\mathbb{Z}_{q-1}$
    satisfying $m_{jj}\,e_j\equiv d_{jj}\pmod{q-1}$;
    \item for every $i<j$, there exists $m_{ij}\in\mathbb{Z}_{q-1}$
    satisfying $m_{ij}\,e_j\equiv d_{ij}\pmod{q-1}$.
\end{enumerate}
Then there exist positive integers $w_1,\ldots,w_n$ such that $F$ is $*$--equivalent to
\[ G = a_1X_1^{e_1} + \cdots + a_nX_n^{e_n} + a-bX_1^{w_1} \cdots X_n^{w_n}. \]
\end{theorem}

\begin{proof}
We first assume that $b \neq 0.$ We form the augmented degree matrices from the displayed sums, with one column for each summand. The augmented degree matrices of $F$ and $G$ are
\[ \widetilde{D}_F=\begin{pmatrix}
1 & 1 & \cdots & 1 & 1 & 1\\
d_{11} & d_{12} & \cdots & d_{1n} & 0 & 1\\
0 & d_{22} & \cdots & d_{2n} & 0 & 1\\
\vdots & & \ddots & \vdots & \vdots & \vdots\\
0 & 0 & \cdots & d_{nn} & 0 & 1
\end{pmatrix},
\quad
\widetilde{D}_G=\begin{pmatrix}
1 & 1 & \cdots & 1 & 1 & 1\\
e_1 & 0 & \cdots & 0 & 0 & w_1\\
0 & e_2 & \cdots & 0 & 0 & w_2\\
\vdots & & \ddots & \vdots & \vdots & \vdots\\
0 & 0 & \cdots & e_n & 0 & w_n
\end{pmatrix}, \]
where the columns $1,\ldots,n$ correspond to the triangular (respectively diagonal) monomials, the $(n+1)$-th column corresponds to the constant term $+a$, and the last column corresponds to the Markoff--Hurwitz monomial.

Taking into account that the polynomials have the same coefficient vector, to prove that they are  $*$--equivalence, it suffices to exhibit a matrix $M\in\mathrm{GL}_{n+1}(\mathbb{Z}_{q-1})$ such that $M\widetilde{D}_G \equiv \widetilde{D}_F\pmod{q-1}$. Define $M$ by blocks as
\[ M=\begin{pmatrix} 1 & \boldsymbol{0}\\ \boldsymbol{0} & U\end{pmatrix}\in\mathrm{Mat}_{n+1}(\mathbb{Z}_{q-1}), \]
where $U=(m_{ij})_{1\le i,j\le n}$ is the upper triangular matrix given by hypotheses~(1) and~(2) (fixing one choice of $m_{ij}$ for each $i<j$ when several exist). 

We first show that $M$ is invertible over $\mathbb{Z}_{q-1}$. Since $U$ is upper triangular with diagonal entries $m_{11},\ldots,m_{nn}$, we have $\det M=\det U=\prod_{j=1}^n m_{jj}$. By hypothesis~(1), each $m_{jj}$ is a unit of $ \mathbb{Z}_{q-1}$, and hence so is $\det M$.  Therefore $M\in\mathrm{GL}_{n+1}(\mathbb{Z}_{q-1})$.

Now, we observe that 
$$
M\widetilde{D}_G
=
\begin{pmatrix}
1 & 1 & \cdots & 1 & 1 & 1 \\[1mm]

m_{11}e_1
& m_{12}e_2
& \cdots
& m_{1n}e_n
& 0
& \displaystyle\sum_{j=1}^{n}m_{1j}w_j \\[1mm]

0
& m_{22}e_2
& \cdots
& m_{2n}e_n
& 0
& \displaystyle\sum_{j=2}^{n}m_{2j}w_j \\[1mm]

\vdots
& \vdots
& \ddots
& \vdots
& \vdots
& \vdots \\[1mm]

0
& 0
& \cdots
& m_{n-1,n}e_n
& 0
& \displaystyle\sum_{j=n-1}^{n}m_{n-1j}w_j \\[1mm]

0
& 0
& \cdots
& m_{nn}e_n
& 0
& m_{nn}w_n
\end{pmatrix}. $$
The congruence $M\widetilde D_G\equiv \widetilde D_F\pmod{q-1}$ is equivalent to the following system of congruences: 

\begin{equation*}
\begin{cases}
m_{ik}\,e_k \equiv d_{ik} \pmod{q-1}, & 1 \leq i \leq k \leq n, \\[4pt]
\displaystyle\sum_{j=t}^{n} m_{tj}\,w_j \equiv 1 \pmod{q-1}, & 1 \leq t \leq n.
\end{cases}
\end{equation*}

By hypotheses~(1) and~(2) there exist $m_{ik} \in \mathbb{Z}_{q-1}$ such that $m_{ik}e_k\equiv d_{ik}\pmod{q-1}$ for every $i\le k$. Since the diagonal entries of $U$ are units, $U\in\mathrm{GL}_n(\mathbb{Z}_{q-1})$, and the system
\[ U \boldsymbol{w}\equiv \mathbf{1}\pmod{q-1},\qquad \mathbf{1}=(1,\ldots,1)^T, \]
admits a unique solution $\boldsymbol{w}=(w_1,\ldots,w_n)^T\in(\mathbb{Z}_{q-1})^n$, which can be computed
explicitly by back-substitution:
\[
w_j\equiv m_{jj}^{-1}\Big(1-\sum_{k=j+1}^{n} m_{jk}\,w_k\Big)\pmod{q-1},
\qquad j=n,n-1,\ldots,1.
\]
Lifting each $w_j$ to its representative in $\{1,2,\ldots,q-1\}$, we obtain positive integers $w_1, \ldots, w_n$; define $G$ accordingly.

It remains to consider the case \(b=0\). In this case, the Markoff--Hurwitz monomial is absent from both \(F\) and \(G\), and therefore the last column must be deleted from both augmented degree matrices. The same block matrix
\begin{equation}
M=
\begin{pmatrix}\label{Matriz M}
1&\boldsymbol{0}\\
\boldsymbol{0}&U
\end{pmatrix}
\end{equation}
is invertible, and the congruences
\[
m_{ij}e_j\equiv d_{ij}\pmod{q-1},
\qquad 1\leq i\leq j\leq n,
\]
show that \(M\) maps every remaining column of \(\widetilde{D}_G\) to the corresponding column of \(\widetilde{D}_F\). Hence \(F\) and \(G\) are \(\ast\)--equivalent also when \(b=0\).
\end{proof}

\begin{corollary}\label{totalmente equivalente}
Under the hypotheses of Theorem~\ref{equivalent}, the polynomials $F$ and $G$ are totally $*$--equivalent.
\end{corollary}
\begin{proof}
Let $M=\operatorname{diag}(1,U)$ be the matrix constructed in the proof of Theorem~\ref{equivalent}. For every $1\le k\le n-1$, consider its  principal submatrix $M_k$ of size $(k+1)\times(k+1)$
\[
M_k=\begin{pmatrix}1&\boldsymbol{0}\\\boldsymbol{0}&U_k\end{pmatrix},
\]
where $U_k$ is the $k\times k$ principal submatrix of $U$. Since $U_k$ is upper triangular and its diagonal
entries $m_{11},\ldots,m_{kk}$ are units in $\mathbb{Z}_{q-1}$, the matrix $M_k$ is invertible.

We set $X_{k+1}=\cdots=X_n=0$ which gives $F_k=\sum_{j=1}^k a_jT_j+a, \,G_k=\sum_{j=1}^k a_jX_j^{e_j}+a$.
Thus, $F_k$ and $G_k$ have the same coefficient vector, and the congruences $m_{ij}e_j\equiv d_{ij}\pmod{q-1}$
for $1\le i\le j\le k$ yield
\[
M_k\widetilde D_{G_k}
\equiv \widetilde D_{F_k}\pmod{q-1}.
\]
Consequently, $F_k$ and $G_k$ are $*$--equivalent for every $1\le k\le n-1$. Together with the $*$--equivalence of
$F_n=F$ and $G_n=G$ established in Theorem~\ref{equivalent}, this proves that $F$ and $G$ are totally $*$--equivalent.
\end{proof}

\begin{remark} \label{observacion 4.3}
Hypotheses~(1) and~(2) of Theorem~\ref{equivalent} admit the following purely
arithmetic reformulation: they hold if and only if, for every $j=1,\ldots,n$,
\begin{itemize}
    \item[\textup{(1$'$)}] $\gcd(d_{jj},\,q-1)=\gcd(e_j,\,q-1)$;
    \item[\textup{(2$'$)}] $\gcd(e_j,\,q-1)\mid d_{ij}$ for every $i<j$.
\end{itemize}
Indeed, the linear congruence $m_{ij}\,e_j\equiv d_{ij}\pmod{q-1}$ admits a
solution $m_{ij}\in\mathbb{Z}_{q-1}$ if and only if $\gcd(e_j,q-1)\mid d_{ij}$,
which gives the equivalence between~(2) and~(2$'$). For $i=j$, multiplication
by a unit of $\mathbb{Z}_{q-1}$ preserves the greatest common divisor with $q-1$;
hence, if $m_{jj}$ is an unit of $\mathbb{Z}_{q-1}$ satisfies
$m_{jj}\,e_j\equiv d_{jj}\pmod{q-1}$, then $\gcd(d_{jj},q-1)=\gcd(e_j,q-1)$.
Conversely, when this equality holds, dividing the congruence by
$g:=\gcd(e_j,q-1)$ reduces it to $m_{jj}\,e_j'\equiv d_{jj}'\pmod{(q-1)/g}$
with $e_j'$ and $d_{jj}'$ both coprime to $(q-1)/g$; the unique solution is a
unit modulo $(q-1)/g$, and by the Chinese Remainder Theorem it lifts to a unit
of $\mathbb{Z}_{q-1}$.

In particular, if $\gcd(e_j,q-1)=1$ for every $j$, then~(2$'$) is automatic
and~(1$'$) reduces to $\gcd(d_{jj},q-1)=1$ for every $j$; the coefficients
$m_{ij}$ are then uniquely determined by $m_{ij}\equiv d_{ij}\,e_j^{-1}
\pmod{q-1}$.
\end{remark}

\begin{remark}
In Theorem~\ref{equivalent}, the exponents $w_1,\ldots,w_n$ were chosen so that the corresponding congruences could be satisfied. Here, we consider the converse situation: the polynomials $F$
and $G$, including all their exponents, are fixed, and we seek sufficient conditions for them to be $*$--equivalent.

The proof follows the same construction as before. Namely, we consider an upper triangular matrix $U=(m_{ij})$ and the corresponding block matrix $M=\operatorname{diag}(1,U)$. The congruences involving the exponents of the triangular and diagonal monomials are unchanged. However, since the exponents $w_1,\ldots,w_n$ are now prescribed, the congruences 
\[
\sum_{j=i}^n m_{ij}w_j\equiv 1\pmod{q-1},
\qquad i=1,\ldots,n,
\]
must be included among the hypotheses when $b\neq 0$. When $b=0$, these congruences are not required, since the
corresponding monomial is absent from both polynomials. This gives the following.
\end{remark}

\begin{theorem}\label{equivalent1}
Let $F = a_1T_1+\cdots+a_nT_n+a - bX_1\cdots X_n$, where $T_i=X_1^{d_{1i}}\cdots X_i^{d_{ii}}$, and $G = a_1X_1^{e_1}+\cdots+a_nX_n^{e_n} +a-bX_1^{w_1}\cdots X_n^{w_n}$, where $d_{ij},e_j,w_j$ are positive integers, $a,a_1,\ldots,a_n\in\mathbb F_q^*$, and $b\in\mathbb F_q$. Suppose that there exist elements $m_{ij}\in\mathbb Z_{q-1}$, for $1\leq i\leq j\leq n$, satisfying:
\begin{enumerate}[\normalfont (i)]
    \item $m_{jj}$ is a unit in $\mathbb Z_{q-1}$ for every $j=1,\ldots,n$;
    \item $m_{ij}e_j\equiv d_{ij}\pmod{q-1}, 1\leq i\leq j\leq n$;
    \item if $b\neq0$, then $\sum_{j=i}^n m_{ij}w_j\equiv1\pmod{q-1}$, $i=1,\ldots,n$.
\end{enumerate}
Then $F$ and $G$ are totally $*$--equivalent.
\end{theorem}

In the particular case where $F$ is fully triangular ($b=0$) and $e_1 = \cdots = e_n = e$, we have the following.

\begin{corollary} \label{coro: ec diag}
Let $F=a_1T_1+\cdots+a_nT_n+a$  where $T_i=X_1^{d_{1i}}\cdots X_i^{d_{ii}},$ with coefficients \(a_i\in\mathbb{F}_q^{*}\), \(a\in\mathbb{F}_q^{*}\), and let \(e\) be a positive integer. Set $g = \gcd(e,q-1).$ If the following two conditions hold:
\begin{enumerate}[{\normalfont (i)}]
   % \item[\textnormal{(i)}] \(b=0\);
   \item 
    \(\gcd(d_{jj},q-1)=g\) for every \(j=1,\ldots,n\);
        \item
    \(g\mid d_{ij}\) for every \(i<j\),
\end{enumerate} then \(F\) is  totally \( * \)--equivalent to the  diagonal polynomial $G = a_1X_1^e + a_2X_2^e + \cdots+a_nX_n^e+a$.
\end{corollary}

\subsection{Estimates for generalized fully triangular equations}

\begin{theorem}\label{equivalente a diagonal}
Let $n\geq 3$, $e\geq 2$, and $\operatorname{char}(\mathbb F_q)\nmid e$.
Let $F=a_1T_1+\cdots+a_nT_n+a-bX_1\cdots X_n$ be a generalized fully
triangular polynomial over $\mathbb F_q$, with
$a,a_1,\ldots,a_n\in\mathbb F_q^*$ and $b\in\mathbb F_q$. Suppose that
$F$ is totally $\ast$--equivalent to
\[
G=a_1X_1^e+\cdots+a_nX_n^e+a-bX_1^{w_1}\cdots X_n^{w_n},
\]
where the $w_i$ are positive integers.
\begin{enumerate}[{\normalfont (i)}]
\item If $b=0$ and $q\geq 4e^2$, then
\[
|N(F)-q^{n-1}|
\leq 2 e^n q^{(n-1)/2}+(4e+1)q^{n-2}.
\]
\item If $b\ne0$, $\sum_{i=1}^n w_i<e$, and $q\geq 4e^2$, then
\[
|N(F)-q^{n-1}|
\leq 7(2e)^n q^{n/2}+(4e+1)q^{n-2}.
\]
\end{enumerate}
\end{theorem}

\begin{proof}
For $1\leq k\leq n$, set $A_k:=((q-1)^k-(-1)^k)/q$.
For $k<n$, the truncation $G_k:=G(X_1,\ldots,X_k,0,\ldots,0)$ is diagonal. We have $G_n=G$,
which is diagonal precisely when $b=0$. For each such diagonal polynomial $G_k$, let $N_{k,S}$
be the number of zeros of $G_k$ in $\fq^k$ with $X_i=0$ for every
$i\in S\subseteq\{1,\ldots,k\}$. If $r=k-|S|\geq 3$, the affine
diagonal estimate of \cite[Remark~4.4]{MR4142162} gives
\begin{equation}\label{eq: NkS}
|N_{k,S}-q^{r-1}|\leq 2(e-1)^r q^{(r-1)/2}.
\end{equation}
For $r=1$, this also follows from $0\leq N_{k,S}\leq e$. For $r=2$,
the diagonal projective curve is smooth of degree $e$. Hence, from \cite[Equation (1)]{MR2206396}  we have the following
estimate: 
\begin{equation*}
|N_{k,S}-q|\leq (e-1)(e-2)\sqrt q+e+1
\leq 2(e-1)^2\sqrt q.
\end{equation*}

Since $a\ne0$, we have $N_{k,\{1,\ldots,k\}}=0$.
By the principle of inclusion--exclusion,
\[
N^*(G_k)
=
\sum_{S\subseteq\{1,\ldots,k\}}(-1)^{|S|}N_{k,S}
=
N(G_k)+\sum_{i=1}^{k-1}(-1)^i\sum_{|S|=i}N_{k,S}.
\]

Since $$A_k:=((q-1)^k-(-1)^k)/q=\sum_{i=0}^{k-1} (-1)^i\binom{k}{i}q^{k-i-1}$$ and $$
\sum_{|S|=i}q^{k-i-1}= \binom{k}{i}q^{k-i-1},$$ we have that
\[
N^*(G_k)-A_k
=
\bigl(N(G_k)-q^{k-1}\bigr)
+
\sum_{i=1}^{k-1}(-1)^i
\sum_{|S|=i}\bigl(N_{k,S}-q^{k-i-1}\bigr).
\]

Applying \eqref{eq: NkS} and \cite[Remark 4.4]{MR4142162}, we obtain
%\begin{equation}\label{nueva estimacion}
\begin{align}\label{O1}\nonumber
|N^*(G_k)-A_k|
&\leq 2(e-1)^kq^{(k-1)/2}
 +2\sum_{i=1}^{k-1}\binom{k}{i}
       (e-1)^{k-i}q^{(k-i-1)/2} \\ 
&=2q^{(k-1)/2}
  \sum_{i=0}^{k-1}\binom{k}{i}(e-1)^{k-i}q^{-i/2}\\\nonumber
&\leq 2q^{(k-1)/2}(e-1+q^{-1/2})^k \\\notag
&\leq 2e^kq^{(k-1)/2}.
\end{align}

We now estimate $N(F)$. Since $a\ne0$, there are no
zeros with $X_1=0$. If the first zero coordinate has index $k+1$, the first $k$ coordinates form a zero of $F_k$ with all coordinates nonzero, and the remaining $n-k-1$ coordinates are arbitrary. Since $F$ is totally $\ast$--equivalent to $G$, according to \cite[Equation (7)]{MR4673988}, we have the following identity 
\begin{equation}\label{eq:first-zero-decomposition}
N(F)=N^*(G)+\sum_{k=1}^{n-1}N^*(G_k)q^{n-k-1}.
\end{equation}
Adding and subtracting the corresponding $A_k$, we obtain
\[
N(F)-q^{n-1}
=
N^*(G)-A_n
+\sum_{k=1}^{n-1}\bigl(N^*(G_k)-A_k\bigr)q^{n-k-1}
+R_n,
\]
where
\(
R_n=A_n+\sum_{k=1}^{n-1}A_kq^{n-k-1}-q^{n-1}.
\)

To compute $R_n$, first note that
\begin{align*}
\sum_{k=1}^{n-1}(q-1)^k q^{n-k-1}
&=q^{n-1}\sum_{k=1}^{n-1}
             \left(\frac{q-1}{q}\right)^k\\
&=q^{n-1}(q-1)
  \left(1-\left(\frac{q-1}{q}\right)^{n-1}\right)\\
&=(q-1)q^{n-1}-(q-1)^n.
\end{align*}
Similarly,
\begin{align*}
\sum_{k=1}^{n-1}(-1)^kq^{n-k-1}
&=(-1)^{n-1}\sum_{j=0}^{n-2}(-q)^j\\
&=(-1)^{n-1}\frac{1-(-q)^{n-1}}{q+1}\\
&=\frac{(-1)^{n-1}-q^{n-1}}{q+1}.
\end{align*}
Consequently,
\begin{align*}
R_n
&=\frac{1}{q}\left((q-1)^n+
  \sum_{k=1}^{n-1}(q-1)^kq^{n-k-1}\right)\\
&\quad-\frac{1}{q}\left((-1)^n+
  \sum_{k=1}^{n-1}(-1)^kq^{n-k-1}\right)-q^{n-1}\\
&=(q-1)q^{n-2}
  -\frac{(-1)^nq-q^{n-1}}{q(q+1)}-q^{n-1}\\
&=-\frac{q^{n-1}+(-1)^n}{q+1}.
\end{align*}
Since $q^{n-1}+1\leq(q+1)q^{n-2}$, we have $|R_n|\leq q^{n-2}$.

On the other hand, by \eqref{O1}, we have
\begin{align*}
\sum_{k=1}^{n-1}|N^*(G_k)-A_k|q^{n-k-1}
&\leq 2\sum_{k=1}^{n-1}e^k q^{(k-1)/2}q^{n-k-1}=2e q^{n-2}\sum_{k=1}^{n-1}
                 \left(\frac{e}{\sqrt q}\right)^{k-1}\\
&
\leq 2e q^{n-2}\sum_{j=0}^{n-2}2^{-j}\leq 4e q^{n-2},
\end{align*}
because $q\geq4e^2$. Therefore
\[
|N(F)-q^{n-1}|
\leq |N^*(G)-A_n|+(4e+1)q^{n-2}.
\]

If $b=0$, then $G_n=G$ is diagonal, so from \eqref{O1} with $k=n$, yields
\[
|N^*(G)-A_n|
\leq 2e^nq^{(n-1)/2}.
\]
This proves~(i). If $b\ne0$ and $\sum_{i=1}^n w_i<e$, then
\cite[Proposition~4.7]{MR4142162} gives
\[
|N^*(G)-A_n|\leq 7(2e)^nq^{n/2},
\]
which proves~(ii).
\end{proof}

\begin{remark}
Coelho and Brochero Mart\'inez \cite{MR4673988} obtain exact formulas
for the number of $\mathbb F_q$--rational zeros of fully triangular
polynomials that are totally $\ast$--equivalent to a linear or quadratic
diagonal polynomial. For a nonzero constant term, their formulas give
$N(F)=q^{n-1}+O(q^{n-2})$. Theorem~\ref{equivalente a diagonal} (i)
extends this order of magnitude to diagonal polynomials of degree $e>2$,
with $n$ and $e$ fixed.
\end{remark}

\begin{remark}
For fixed $n$ and $e$, the error bound in
Theorem~\ref{equivalente a diagonal} (ii) has order $q^{n-2}$ for
$n\geq4$, which improves the order $q^{n-3/2}$ of
Theorem~\ref{prop:bound-H} when both estimates apply. For $n=3$ 
both bounds have order $q^{3/2}$. 
\end{remark}

\subsection{Estimates for generalized Markoff–Hurwitz equations}
We now use \(*\)--equivalence to transfer point-count estimates between generalized fully triangular and generalized Markoff–Hurwitz polynomials. In particular, this approach yields estimates for some generalized Markoff–Hurwitz polynomials that fall outside the scope of the results in Section \ref{Hurwitz}. We consider the polynomials $G=a_1X_1^{e_1}+\cdots+a_nX_n^{e_n}+a-bX_1^{w_1}\cdots X_n^{w_n}\in \fq[X_1,\ldots,X_n]$ and 
\begin{equation}\label{sec MH definicion de F}
  F=a_1T_1+\cdots+a_nT_n+a-bX_1\cdots X_n,  
\end{equation}
where $T_i=X_1^{d_{i1}}\cdots X_i^{d_{ii}},$
$a,a_1,\ldots,a_n,b\in\mathbb F_q^*$.

\begin{proposition}

Suppose that $F$ and $G$ are
$\ast$--equivalent. Set
$D=\max_{1\leq i\leq n}\deg T_i,\,\, $  and $E=\max_{1\leq i\leq n}e_i.$
Then
$$
|N(G)-N(F)|
\leq
\max\{(n-1)D,nE\}\,q^{n-2}.
$$
\end{proposition}

\begin{proof}
Since $F$ and $G$ are $\ast$--equivalent,
we have
$N^*(F)=N^*(G).$
For a polynomial $H$, let
$Z(H)=N(H)-N^*(H)$
denote the number of zeros of $H$ having
at least one zero coordinate.
It follows that
$N(G)-N(F)=Z(G)-Z(F).$
We first estimate $Z(F)$.
Since $a\neq 0$ and every monomial $T_i$
is divisible by $X_1$, the equation
$F=0$ has no solutions with $X_1=0$.
For each $j=2,\ldots,n$, setting
$X_j=0$ gives
\[
F\big|_{X_j=0}
=a+\sum_{i=1}^{j-1}a_iT_i.
\]
This is a nonzero polynomial of degree
at most $D$ in $j-1$ variables.
By  \cite [Chapter 6, Theorem 6.13]{LidlNiederreiter1983}
%he elementary bound for the number
%of zeros of a nonzero polynomial over
%$\mathbb F_q$,
it has at most
$Dq^{j-2}$
zeros in $\mathbb F_q^{j-1}$.
Since the remaining $n-j$ coordinates
are arbitrary, we obtain
\[
|\{\boldsymbol{x}\in\mathbb F_q^n:
F(\boldsymbol{x})=0,\ x_j=0\}|
\leq Dq^{n-2}.
\]
Consequently,
$
0\leq Z(F)\leq (n-1)Dq^{n-2}.
$

We now estimate $Z(G)$.
For each $j=1,\ldots,n$, setting
$X_j=0$ gives
\[
G\big|_{X_j=0}
=a+\sum_{\substack{1\leq i\leq n\\i\neq j}}
a_iX_i^{e_i}.
\]
This is a nonzero polynomial of degree
at most $E$ in $n-1$ variables.
Therefore,
\[
|\{\boldsymbol{x}\in\mathbb F_q^n:
G(\boldsymbol{x})=0,\ x_j=0\}|
\leq Eq^{n-2}.
\]
Summing over all $j$, we obtain
$0\leq Z(G)\leq nEq^{n-2}.$
Combining these inequalities yields
\[
-(n-1)Dq^{n-2}
\leq Z(G)-Z(F)
\leq nEq^{n-2}.
\]

Since
$N(G)-N(F)=Z(G)-Z(F),$
we conclude that
\[
|N(G)-N(F)|
\leq
\max\{(n-1)D,nE\}\,q^{n-2}.\qedhere
\]
\end{proof}
\begin{theorem}\label{thm: equivFG}
Under the hypotheses of the previous
proposition, assume further that $F$ defined as \eqref{sec MH definicion de F}
satisfies the hypotheses of Theorem \ref{prop:bound-H}.
Then
\[
|N(G)-q^{n-1}|
\leq 
6\,D^{13/3}\,q^{n-3/2}
+\max\{(n-1)D,nE\}
q^{n-2}.
\]
\end{theorem}

\begin{proof}
We have that
\[
|N(G)-q^{n-1}|
\leq
|N(G)-N(F)|+|N(F)-q^{n-1}|.
\]
The assertion follows directly from
the previous proposition and
Corollary \ref{cor:simplified}.
\end{proof}

The estimate of \cite[Theorem 4.5] {MR4142162} can also be applied to
generalized Markoff--Hurwitz equations with distinct diagonal
exponents, provided that they are $*$--equivalent to a
generalized Markoff--Hurwitz equation with a common diagonal
exponent. The following result gives a sufficient arithmetic
condition for this equivalence and consequently yields the
improved estimate.

\begin{proposition}
Let
\(
G=a_1X_1^{e_1}+\cdots+a_nX_n^{e_n}+a
-bX_1^{w_1}\cdots X_n^{w_n},
\)
where $a,a_1,\ldots,a_n,b\in\mathbb F_q^*$ and
$e_1,\ldots,e_n,w_1,\ldots,w_n$ are positive integers.
Suppose that there exist an integer $e\geq 2$ and units
$m_1,\ldots,m_n\in\mathbb Z_{q-1}$ such that
\[
m_i e\equiv e_i\pmod{q-1}
\quad\text{and}\quad
m_i v_i\equiv w_i\pmod{q-1},
\qquad 1\leq i\leq n,
\]
for some positive integers $v_1,\ldots,v_n$ satisfying 
\(
v_1+\cdots+v_n<e.
\)
Then $G$ is totally $*$--equivalent to
\(
\widetilde G
=a_1X_1^e+\cdots+a_nX_n^e+a
-bX_1^{v_1}\cdots X_n^{v_n}.
\)

In particular, if $n\geq 3$, $p\nmid e$, and $q\geq 4e^2$, then
\[
\left|N(G)-q^{n-1}\right|
\leq 7(2e)^nq^{n/2}+(4e+1)q^{n-2}.
\]
\end{proposition}

\section{Examples}\label{ejemplos}

In this section, we present examples illustrating the applicability of the results obtained in the previous sections. Our aim is to highlight the different irreducibility criteria and point-counting estimates, showing how they apply to distinct families of generalized fully triangular and Markoff-Hurwitz polynomials. In particular, we consider examples for which the hypotheses of one criterion hold while those of another do not, illustrating the complementary nature of the approaches based on singular loci, Newton polytopes, and $*$--equivalence.
 
%------------------------------------------------------
\begin{comment}
\begin{example} 

Consider, for $n=3$,
\[
f=X_1^3+X_1X_2^2+X_1X_2X_3+a,
\qquad a\in\mathbb F_q^*,
\]
with $p\neq3$.

Here
\[
f_t=X_1^3+X_1X_2^2+X_1X_2X_3,
\]
so $I=\{1,2,3\}$ and $m=1$. The only variable that occurs in every
term of $f_t$ is $X_1$, and it occurs with exponent $1$ in the last
two terms. Thus, condition $(A_2)$ holds.

Consequently,
\[
\dim\operatorname{Sing}(V(f_t))\leq0
\]
in $\mathbb P^2$, and the projective closure of $V(f)$ is absolutely
irreducible.

The projective point-count estimate therefore gives
\[
\left|
|V(f)(\mathbb F_q)|-q^2
\right|
\leq
2q^{3/2}
+
112q
+
4p_1.
\]

The important feature of this example is not the numerical constant,
but the fact that the leading error is of order $q^{3/2}$.
\end{example}
\end{comment}

\begin{example} When \(b=0\), the monomial gcd condition in Theorem~\ref{prop:bound-H}(ii) implies the exponent gcd condition in
Theorem~\ref{prop:bound-H}{(iii)}. The following example shows that the converse
fails. Let \(q\) be odd and consider
\[
F=X_1^4+X_1^2X_2^2+X_1^2X_2X_3+a,
\qquad a\in\mathbb F_q^*.
\]
Here \(b=0\) and \(\gcd(4,2,1)=1\), so \(F\) satisfies condition (iii) in Theorem~\ref{prop:bound-H}.

However, all three nonconstant monomials have degree \(D=4\), so
\(I=\{1,2,3\}\) and \(i_0=1\). However,
\[
\gcd(X_1^4,X_1^2X_2^2,X_1^2X_2X_3)=X_1^2\ne X_1.
\]
Thus the monomial gcd hypothesis of Theorem~\ref{prop:bound-H}(ii) fails. By Theorem~\ref{prop:bound-H}, we obtain
\[
\bigl|N(F)-q^2\bigr|
\le 6q^{3/2}+5\cdot 4^{13/3}q.
\]
\end{example}

\begin{example} The next example, with \(b\ne 0\), shows that condition (ii) of Theorem~\ref{prop:bound-H} can hold even when the convex-hull condition (iv) fails. Over \(\mathbb F_5\), consider
\[
F=X_1+X_1X_2^3+X_1^2X_2X_3+1-2X_1X_2X_3.
\]
Here \(D=4>3=n\), and none of the diagonal exponents \(1,3,1\) is divisible by \(5\). The monomials of degree \(4\) are \(T_2\) and \(T_3\), so \(I=\{2,3\}\) and \(i_0=2\). Since
\[
\gcd(X_1X_2^3,X_1^2X_2X_3)=X_1X_2,
\]
condition (ii) holds.

To check the convex-hull condition (iv), write
\[
(1,1,1)=\lambda_1(1,0,0)+\lambda_2(1,3,0)
        +\lambda_3(2,1,1).
\]
The third coordinate gives \(\lambda_3=1\), the second gives
\(\lambda_2=0\), and the first gives \(\lambda_1=-1\). Hence the nonnegativity condition in (iv) fails.
\end{example}

\begin{example} The following example exhibits a generalized fully triangular polynomial $F$ satisfying condition (iv) of Theorem~\ref{prop:bound-H} but not condition (ii). We also show that $F$ is not totally $*$--equivalent to any generalized Markoff-Hurwitz polynomial with equal diagonal exponents. Therefore, the point estimate given by Theorem~\ref{prop:bound-H} applies, while the obstruction to total $*$--equivalence shows that the estimates obtained in Section 5 cannot be transferred to this example through the equivalence considered there. 

Let $q=13$, and consider the generalized fully triangular polynomial
\[
F(X_1,X_2,X_3)
=a_1X_1^2+a_2X_1X_2^3
+a_3X_1^2X_2^2X_3^2+a-bX_1X_2X_3,
\]
where $a,a_1,a_2,a_3,b\in\mathbb{F}_{13}^*$.

We first observe that $F$ satisfies the hypotheses of
Theorem~\ref{prop:bound-H}(iv). Indeed, the exponents of the triangular monomials are
\[
d_{11}=2,\quad d_{12}=1,\quad d_{22}=3,\quad
d_{13}=d_{23}=d_{33}=2.
\]
In particular,
\[
\gcd\{d_{ji}:1\leq j\leq i\leq 2\}
=\gcd(2,1,3)=1.
\]
Moreover, the conditions on the parameters $\lambda_i$ are
satisfied by taking
\[
\lambda_1=\lambda_2=0,\qquad \lambda_3=\frac12.
\]
Indeed, for $i=1,2,3$, respectively, we have
\[
\sum_{j=i}^3\lambda_jd_{ij}=1,
\qquad
\lambda_1+\lambda_2+\lambda_3=\frac12\leq1.
\]
Consequently, $F$ is absolutely
irreducible.

On the other hand, the maximum degree among the triangular
monomials is $D=6>3$, and the only monomial of degree $D$ is
$T_3=X_1^2X_2^2X_3^2$. Thus, $I=\{3\}$ and
\[
\gcd\{T_i:i\in I\}=X_1^2X_2^2X_3^2,
\]
which is not of the form $X_1\cdots X_{i_0}$.
Therefore, condition (ii) of Theorem~\ref{prop:bound-H}, which is based on
the singular locus, is not satisfied.

We now show that $F$ is not totally $*$--equivalent to any
generalized Markoff--Hurwitz polynomial with equal diagonal
exponents. Suppose, by contradiction, that $F$ is totally
$*$--equivalent to
\[
G(X_1,X_2,X_3)
=a_1X_1^e+a_2X_2^e+a_3X_3^e
+a-bX_1^{w_1}X_2^{w_2}X_3^{w_3}
\]
for some positive integers $e,w_1,w_2,w_3$.

For $k=1,2,3$, let $F_k$ and $G_k$ be the polynomials
obtained by setting $X_{k+1}=\cdots=X_3=0$. Since $F$ and
$G$ are totally $*$--equivalent, the polynomials $F_k$ and
$G_k$ are $*$--equivalent for every $k$.

We use the definition of $*$--equivalence in terms of the
augmented degree matrices. For each $k$, consider a vector
whose only possibly nonzero entries correspond to the
monomial $T_k$ and the constant term, with these two entries
equal to $t$ and $-t$, respectively. The first row of the
augmented degree matrix vanishes on this vector. The remaining
rows show that this vector belongs to the kernel associated
with $F_k$ if and only if
\[
d_{1k}t\equiv\cdots\equiv d_{kk}t\equiv0
\pmod{q-1}.
\]
For $G_k$, the corresponding condition is simply
\[
et\equiv0\pmod{q-1}.
\]
Since $F_k$ and $G_k$ are $*$--equivalent, their augmented
degree matrices have the same kernel. Hence, for every
$k=1,2,3$,
\[
\gcd(d_{1k},\ldots,d_{kk},q-1)
=\gcd(e,q-1).
\]
However, since $q-1=12$, our choice of exponents gives
\[
\begin{aligned}
\gcd(d_{11},12)&=2,\\
\gcd(d_{12},d_{22},12)&=1,\\
\gcd(d_{13},d_{23},d_{33},12)&=2.
\end{aligned}
\]
These three values cannot all be equal to $\gcd(e,12)$,
which is a contradiction. Therefore, $F$ is not totally
$*$--equivalent to any generalized Markoff--Hurwitz polynomial
with equal diagonal exponents.
\end{example}

\begin{example}
Let $q=7$ and consider the generalized Markoff--Hurwitz polynomial
\[
G=X_1^5+X_2^5+X_3^5+1-X_1X_2^2X_3
\]
over $\mathbb F_7$. Since $n=3$, $e=5$, $\operatorname{char}(\mathbb F_7)=7$
does not divide $e$, and
\[
w_1+w_2+w_3=1+2+1=4<5=e,
\]
the hypotheses of Proposition~\ref{perez-privitelli} are satisfied.

Now consider the generalized fully triangular polynomial
\[
F=X_1^5+X_1^5X_2^5
  +X_1^{20}X_2^{25}X_3^5+1-X_1X_2X_3.
\]
We show that $F$ is totally $*$--equivalent to $G$.

Taking the columns in the order of the triangular (respectively,
diagonal) monomials, the constant term, and the mixed monomial, we
obtain the following augmented degree matrices modulo $q-1=6$:
\[
\widetilde D_F=
\begin{pmatrix}
1&1&1&1&1\\
5&5&2&0&1\\
0&5&1&0&1\\
0&0&5&0&1
\end{pmatrix},
\qquad
\widetilde D_G=
\begin{pmatrix}
1&1&1&1&1\\
5&0&0&0&1\\
0&5&0&0&2\\
0&0&5&0&1
\end{pmatrix}.
\]
Consider the matrix
\[
M=
\begin{pmatrix}
1&0&0&0\\
0&1&1&4\\
0&0&1&5\\
0&0&0&1
\end{pmatrix}.
\]
Since $\det(M)=1$, the matrix $M$ is invertible over $\mathbb Z_6$.
Moreover, a direct computation gives
\[
M\widetilde D_G\equiv \widetilde D_F\pmod 6.
\]
Indeed, the exponents of the mixed monomial are transformed according
to
\[
\begin{pmatrix}
1&1&4\\
0&1&5\\
0&0&1
\end{pmatrix}
\begin{pmatrix}
1\\2\\1
\end{pmatrix}
=
\begin{pmatrix}
7\\7\\1
\end{pmatrix}
\equiv
\begin{pmatrix}
1\\1\\1
\end{pmatrix}
\pmod 6.
\]
Thus, $F$ and $G$ are $*$--equivalent.

Furthermore, the leading principal submatrices of $M$ are invertible
over $\mathbb Z_6$. Hence the same argument applies to every
truncation, and $F$ and $G$ are totally $*$--equivalent.

Although $q=7$ does not satisfy the condition $q\geq 4e^2$
required in Theorem~\ref{equivalente a diagonal}, an estimate for $N(F)$ can still be obtained
by following the transfer argument in its proof. 
\end{example}

\begin{example}
Let $q=4$, and consider the generalized Markoff--Hurwitz polynomial
\[
G=X_1^2+X_2^4+X_3^6+1-X_1^2X_2^2X_3^2.
\]
We show that an estimate for the number of $\mathbb{F}_4$-rational
zeros of $G$ can be obtained by transferring an estimate from a
generalized fully triangular polynomial that is $*$--equivalent to $G$.

Consider
\[
F=X_1^2+X_1X_2+X_1^3X_2^3X_3^3+1-X_1X_2X_3.
\]
The triangular monomials are
\[
T_1=X_1^2,\qquad
T_2=X_1X_2,\qquad
T_3=X_1^3X_2^3X_3^3.
\]
In particular, $D=\max_i\deg T_i=9$.

We first verify that $F$ and $G$ are $*$--equivalent. Since
$q-1=3$, their augmented degree matrices, with the monomials
ordered as they appear in the polynomials and entries taken modulo $q-1=3$, are
\[
\widetilde D_G=
\begin{pmatrix}
1&1&1&1&1\\
2&0&0&0&2\\
0&1&0&0&2\\
0&0&0&0&2
\end{pmatrix},
\qquad
\widetilde D_F=
\begin{pmatrix}
1&1&1&1&1\\
2&1&0&0&1\\
0&1&0&0&1\\
0&0&0&0&1
\end{pmatrix}.
\]
The matrix
\[
M=
\begin{pmatrix}
1&0&0&0\\
0&1&1&0\\
0&0&1&1\\
0&0&0&2
\end{pmatrix}
\]
is invertible over $\mathbb{Z}_3$, since its determinant is $2$.
Moreover,
\[
M\widetilde D_G\equiv \widetilde D_F\pmod 3.
\]
It follows that $F$ and $G$ are $*$--equivalent. 

We next verify that $F$ satisfies the hypotheses of Theorem~\ref{prop:bound-H}.
Indeed, $b=1\ne0$, and
\[
\gcd(d_{11},d_{12},d_{22})=\gcd(2,1,1)=1.
\]
Furthermore, with $(\lambda_1,\lambda_2,\lambda_3) =\left(0,0,1/3\right)$, 
\[
2\lambda_1+\lambda_2+3\lambda_3=1,\qquad
\lambda_2+3\lambda_3=1,\qquad
3\lambda_3=1,
\]
and $\lambda_1+\lambda_2+\lambda_3=1/3\leq1$.
Thus, by Theorem~\ref{prop:bound-H}(iv), $F$ is absolutely irreducible.

On the other hand, Theorem~\ref{thm: estimateG} cannot be applied directly to $G$. Indeed, its hypotheses require the existence of an index $j$ such that $p\nmid e_j$, whereas here $p=2$ and $(e_1,e_2,e_3)=(2,4,6)$. In fact, $G$ is reducible over
$\mathbb{F}_4$, since 
\[
G=
\left(X_1+X_2^2+X_3^3+1+X_1X_2X_3\right)^2.
\]

Nevertheless, since $F$ and $G$ are $*$--equivalent, Theorem~\ref{thm: equivFG} allows us to transfer the estimate for $N(F)$ to $N(G)$. This example illustrates how $*$--equivalence can be used to obtain point estimates for a generalized Markoff--Hurwitz polynomial even when the direct application of Theorem~\ref{thm: estimateG} is not possible.
\end{example}

\bibliographystyle{acm}
\bibliography{references.bib}

\end{document}